%% file: main.tex
\pdfoutput=1
\PassOptionsToPackage{sort&compress}{natbib}
\documentclass[preprint,12pt,nopreprintline]{elsarticle}
\usepackage{amsmath,amssymb}
\usepackage{tikz}
\usepackage{placeins}
\usepackage[hidelinks]{hyperref}
\newtheorem{theorem}{Theorem}
\newproof{pf}{Proof}
\makeatletter
\def\ps@pprintTitle{%
  \let\@oddhead\@empty
  \let\@evenhead\@empty
  \def\@oddfoot{}%
  \let\@evenfoot\@oddfoot}
\makeatother

\begin{document}
\begin{frontmatter}
\title{Stable harmonically enriched spectral elements for high-fidelity simulation}
\author[mpcdf]{Mou Lin\fnref{equal}}
\author[tsinghua]{Dongan Li\fnref{equal}}
\author[xmu]{Xiaolin Bai}
\author[tsinghua]{Shengli Chen\corref{cor}}
\ead{shenglichen@sz.tsinghua.edu.cn}
\cortext[cor]{Corresponding author.}
\fntext[equal]{These authors contributed equally to this work and share first authorship.}
\affiliation[mpcdf]{organization={Max Planck Computing and Data Facility},
  addressline={Gie{\ss}enbachstra{\ss}e 2}, postcode={85748}, city={Garching}, country={Germany}}
\affiliation[tsinghua]{organization={Institute for Ocean Engineering, Shenzhen International Graduate School, Tsinghua University},
  addressline={Lishui Road 2279}, postcode={518055}, city={Shenzhen}, country={China}}
\affiliation[xmu]{organization={State Key Laboratory of Marine Environmental Science, and Department of Physical Oceanography, College of Ocean and Earth Sciences, Xiamen University},
  postcode={361102}, city={Xiamen}, country={China}}
\input{sections/abstract}
\end{frontmatter}

\input{sections/introduction}
\input{sections/formulation}
\input{sections/poisson}

\input{sections/applications}
\input{sections/conclusions}
\input{sections/declarations}

\bibliographystyle{elsarticle-num}
\bibliography{references}
\end{document}

%% file: sections/abstract.tex
\begin{abstract}
We develop a stable harmonically enriched spectral element method that overcomes the finite-precision breakdown of Tchebycheffian B-splines (TB-splines) in high-fidelity simulation. As harmonic pairs accumulate, they lie nearly inside the polynomial subspace, and standard TB basis conversions lose digits to cancellation. We prove a nodal lifting theorem: for any fundamental period exceeding the reference interval, nodal values determine the enriched field uniquely and depart from the polynomial interpolant by a rank-$2m$ correction for $m$ harmonic pairs. Because this correction vanishes on the polynomial subspace, the enrichment is governed entirely by the harmonic remainders outside it. Our orthogonalized Legendre remainder (OLR) construction therefore computes these remainders analytically and orthogonalizes them before basis assembly, preserving the exact space while removing cancellation. In same-space tests, standard TB conversions degrade to $O(10^{-6})$ error at eight pairs, and neither endpoint normalization nor single-pair restriction removes this limit, whereas OLR stays near machine precision. For a Poisson problem on a multiply connected curved domain, the TB error degrades back toward $10^{-6}$ with more pairs, whereas OLR converges past $10^{-12}$ with 22--34\% less online time than polynomial spectral elements. In three physical applications, OLR reaches errors below $10^{-10}$ in curved-basin acoustics and Vlasov--Poisson Landau damping with 20--50\% less solution time at matched accuracy than polynomial spectral elements and single-pair TB, and resolves the overturning interface of a shoaling internal wave at coarse resolution against refined MITgcm solutions. Harmonic enrichment thus becomes reliable in finite precision across complex geometries and multiphysics problems.
\end{abstract}


%% file: sections/introduction.tex
\section{Introduction}
\label{sec:introduction}

Enriching a Galerkin trial space with functions adapted to the expected solution can improve accuracy beyond what polynomial refinement achieves at the same dimension. Partition-of-unity and generalized finite element methods insert such functions directly into the local space~\cite{melenk1996partition,strouboulis2001generalized}. Isogeometric discretizations~\cite{hughes2005iga} admit them through generalized and tension B-splines~\cite{manni2011generalized,manni2011tension}, or through plane waves matched to the wavenumber of a Helmholtz problem~\cite{dinachandra2018puiga}. For oscillatory fields a natural choice is to add sine--cosine pairs to a polynomial basis. Tchebycheffian B-splines (TB-splines) make this choice systematic~\cite{hiemstra2020tcheb}. Raval, Manni and Speleers generated local spaces as null spaces of constant-coefficient differential operators, so that polynomials and several harmonic pairs can coexist on each knot span~\cite{raval2023tb}. In their Galerkin experiments, a constant combined with up to three harmonic pairs, integer multiples of one fundamental frequency, represents the geometry exactly, and the mesh is refined from a single span to establish optimal convergence. Here we fix the polynomial degree and add harmonic pairs on a single span to approximate oscillatory solutions, which takes the enrichment well beyond the range tested there. In exact arithmetic each additional harmonic pair enlarges the local space by two independent directions, and the best approximation from the enlarged space can only improve.

Whether this gain is realized in computation depends on how the basis and its derivatives are formed. Speleers gave a general procedure for computing TB basis functions and observed that the high-order endpoint derivatives entering the basis conversion can amplify numerical errors when the local space is high-dimensional~\cite{speleers1020}. In an elliptic problem such errors enter the stiffness matrix before the linear system is solved. A comparison with a continuum solution does not separate them from the approximation error of the space, the reconstruction of sampled data or the error of the linear solver. When the computed error stops decreasing as harmonic pairs are added, does the limit belong to the enriched space itself or to the way its basis is computed?

Two features of harmonic enrichment make the basis difficult to compute. First, the direction contributed by a harmonic $h$ is carried by its remainder $h-\Pi_d h$ outside the retained polynomials $\mathbb P_d$, where $\Pi_d$ denotes projection onto $\mathbb P_d$. When $h$ is well approximated by polynomials, this remainder is small compared with $h$, and evaluating it as a difference of nearly equal function values loses significant digits. Fourier extension theory, which studies trigonometric expansions restricted to an interval shorter than their period, distinguishes the resolving power of such spaces from the conditioning of their coefficient problems and the accuracy of the recovered functions~\cite{huybrechs2010fourier,adcock2014resolution,adcock2014stability}. Second, the remainders of harmonics with the same parity can be nearly linearly dependent. Enriched finite element methods address such dependence by orthogonalization. The stable generalized finite element method removes the local interpolant from each enrichment function~\cite{babuska2012stable}. Quasi-orthogonalization improves the conditioning of enriched elements~\cite{agathos2019unified}, and in electronic structure calculations local enrichment functions are orthogonalized against the classical finite element space~\cite{rufus2021orthogonalized}. For high-order acoustic elements, Olto et al.\ projected each boundary-layer enrichment against both the polynomial space and the preceding enrichment directions~\cite{olto2022stabilized}. These constructions assume that the components to be orthogonalized are available accurately. For harmonic enrichment the difficulty begins one step earlier, in computing the remainders themselves. For Gaussian radial basis functions, the RBF-QR method of Fornberg, Larsson and Flyer met an analogous difficulty with an analytic change of basis in coefficient space~\cite{fornberg2011stable}.

In this paper we compute the harmonic remainders directly from the Legendre expansion of each harmonic and orthogonalize them before forming the nodal basis, so that each added harmonic pair contributes the accuracy it provides in exact arithmetic. We refer to this orthogonalized Legendre remainder construction as OLR. The construction grew out of our earlier B-spline--Fourier pseudospectral method~\cite{li2027bspf}, which represents a non-periodic field on a uniform grid as a B-spline part that carries the boundary behaviour plus a Fourier part that resolves the periodic residual. Here we carry this polynomial-plus-harmonic splitting over to nodal Galerkin elements. The construction follows the idea of stable representations of enriched spaces~\cite{fornberg2011stable,babuska2012stable}. In exact arithmetic it spans the same space and yields the same Galerkin solution as the TB construction. In finite precision its stability shows in the conversion to nodal coordinates, which remains well conditioned, with condition numbers below eight for every number of harmonic pairs tested.

Section~\ref{sec:formulation} introduces the enriched space and its nodal lifting, examines where the general construction loses accuracy, and develops the stable construction together with its conforming Galerkin discretization on curved elements. Section~\ref{sec:poisson} separates basis construction error from approximation error in model pressure problems. Section~\ref{sec:applications} considers field solves in basin acoustics, Landau damping and internal-wave shoaling. Section~\ref{sec:conclusions} summarizes the findings.

%% file: sections/formulation.tex
\section{Stable nodal bases for harmonic enrichment}
\label{sec:formulation}

\subsection{Harmonically enriched polynomial spaces}
\label{sec:space}

Let $I=[0,1]$ be the reference interval. We enrich the polynomials of degree at most $d$ with the first $m$ harmonics of a fundamental period $T>0$,
\begin{equation}
 X_T=\mathbb P_d\oplus\operatorname{span}\{\cos(\omega_j\xi),\sin(\omega_j\xi)\}_{j=1}^m,
 \qquad \omega_j=\frac{2\pi j}{T},\qquad n=d+1+2m .
 \label{eq:bspf-candidate}
\end{equation}
The generating functions are linearly independent for every period, so the space has dimension $n$. In the framework of Raval, Manni and Speleers~\cite{raval2023tb}, $X_T$ is the null space of a constant-coefficient differential operator: a root of multiplicity $d+1$ at zero generates the polynomials, and each pair of conjugate imaginary roots generates one cosine and one sine. Their Galerkin experiments examined mesh convergence for a constant combined with one to three harmonic pairs, including the single-span case. Here we fix the polynomial part at degree seven, add harmonic pairs one at a time on a single reference span, and focus on a stable nodal basis for the resulting space. Because all frequencies are integer multiples of the fundamental one, each step retains the wavelengths already present and adds the next shorter one.

The period sets the scale of all reference wavelengths, and its choice involves a trade-off that is clearest in the language of Fourier extensions. After the change of variable $s=2\xi-1$ and a shift of phase, the harmonics become trigonometric functions of period $2T$ on $[-1,1]$. Together with the constant they span a Fourier extension space of degree $m$~\cite{huybrechs2010fourier}, for which two results quantify the effect of the period. Adcock and Huybrechs~\cite{adcock2014resolution} showed that resolving a highly oscillatory exponential requires asymptotically $r(T)$ degrees of freedom per wavelength. Adcock, Huybrechs and Martín-Vaquero~\cite{adcock2014stability} showed that a function analytic in a sufficiently large neighbourhood of the interval is approximated with an error that decreases geometrically, at a rate governed by $\rho(T)$. The two constants are
\begin{equation}
 r(T)=2T\sin\!\left(\frac{\pi}{2T}\right),\qquad
 \rho(T)=\cot^2\!\left(\frac{\pi}{4T}\right),
 \label{eq:fe-resolution}
\end{equation}
and both increase with the period. A longer period therefore accelerates geometric convergence for smooth targets, but makes each oscillation more expensive to resolve: as the period grows from the length of the interval, the number of degrees of freedom per wavelength rises from two towards~$\pi$.

We settle this trade-off by prescribing the geometric factor. Requiring $\rho(T)=3$ gives $T=3/2$, for which resolving an oscillation costs about 2.6 degrees of freedom per wavelength. The value three is a design parameter that selects one point on the resolution--convergence curve; it is not an optimum. Both estimates, moreover, concern the one-dimensional harmonic component alone. The error of the enriched Galerkin discretization depends in addition on the element maps, the sampled loads and the construction of the basis, which the following sections examine. All computations in this paper use $d=7$ and $T=3/2$ on every reference element and for every load, while the analysis of Section~\ref{sec:lifting} holds for any period longer than the reference interval.

\subsection{The nodal lifting}
\label{sec:lifting}

In a nodal element the degrees of freedom are the values of the field at $n$ distinct nodes $\xi_1<\cdots<\xi_n$ in $I$, and the field between the nodes is recovered by interpolation in the local space. Interpolation in $X_T$ and in the polynomial space $\mathbb P_{n-1}$ of a spectral element of the same dimension defines two nodal liftings,
\begin{equation}
 \mathcal L_T=(E_n|_{X_T})^{-1},\qquad
 \mathcal L_{\rm SEM}=(E_n|_{\mathbb P_{n-1}})^{-1},\qquad
 E_nv=\bigl(v(\xi_1),\ldots,v(\xi_n)\bigr),
 \label{eq:nodal-lift}
\end{equation}
where $E_n$ denotes evaluation at the nodes. Both map the same nodal data to a field on $I$, but in general to different fields. The polynomial lifting exists for any distinct nodes. For the enriched lifting this is not automatic, because a combination of harmonics can vanish at many points, and the period must be restricted. Theorem~\ref{prop:lifting} gives a condition under which $\mathcal L_T$ is well defined and describes exactly how it differs from $\mathcal L_{\rm SEM}$.

\begin{theorem}
\label{prop:lifting}
Let $T>1$, $n=d+1+2m$, and let $\xi_1<\cdots<\xi_n$ be distinct nodes in $I$. Then $X_T\cap\mathbb P_{n-1}=\mathbb P_d$, the restriction $E_n|_{X_T}$ is invertible, and the lifting difference $C_T=\mathcal L_T-\mathcal L_{\rm SEM}$ satisfies
\begin{equation}
 E_n C_T=0,\qquad \ker C_T=E_n(\mathbb P_d),\qquad
 \operatorname{rank} C_T=2m .
 \label{eq:lift-difference}
\end{equation}
\end{theorem}

The full proof is given in Section~S1 of the supplementary material; its key step is a zero-counting argument. Differentiating a function in $X_T$ $d$ times reduces its polynomial part to a constant, leaving a trigonometric polynomial of degree at most $m$. Because the interval is shorter than the period, such a trigonometric polynomial has at most $2m$ zeros in $I$ unless it vanishes identically. If the function vanished at all $n$ nodes, however, Rolle's theorem would give its $d$th derivative at least $n-d=2m+1$ zeros. The derivative, and hence the function itself, must therefore vanish.

The condition $T>1$ thus requires the reference interval to be shorter than the fundamental period. The same zero count remains valid when zeros are counted with multiplicity, so under this condition every Hermite interpolation problem in $X_T$ is uniquely solvable. In the terminology of Carnicer, Mainar and Pe\~na~\cite{carnicer2004critical}, $X_T$ is an extended Chebyshev space on every interval shorter than $T$, and its critical length is at least $T$. For a general constant-coefficient operator, only a bound set by the shortest period in the space is available~\cite{beccari2020critical}, which here would be smaller by a factor $2m$; the stronger bound reflects the fact that all frequencies are integer multiples of one fundamental frequency. The condition is sufficient but not necessary. Adding polynomials can raise the critical length beyond the period: the space spanned by the quadratic polynomials together with $\cos t$ and $\sin t$, for example, has a critical length of about 8.99, well beyond its period $2\pi$~\cite{carnicer2004critical}. Beccari, Casciola and Mazure~\cite{beccari2020critical} give a numerical procedure for computing critical lengths of such spaces when a sharper condition is required.

Theorem~\ref{prop:lifting} also identifies the part of each harmonic that a numerical construction must capture. Let $\Pi_d$ be the $L^2(I)$-orthogonal projection onto $\mathbb P_d$. Splitting a harmonic into its projection and its remainder gives
\begin{equation}
 h=\Pi_dh+r,\qquad C_TE_nh=C_TE_nr,
\end{equation}
where the second identity holds because nodal data sampled from a polynomial of degree at most $d$ lie in the kernel of $C_T$. The polynomial part of a harmonic is thus reproduced identically by both liftings, and the $2m$ directions in which the enriched lifting departs from the polynomial one are determined entirely by the remainders. Figure~\ref{fig:galerkin-schematic}(a) illustrates the smallest case, a constant enriched by one harmonic pair: three nodal values sampled from a harmonic lift to the harmonic itself in $X_T$ and to its interpolant in $\mathbb P_2$. The theorem counts these directions in exact arithmetic. Whether a computation resolves them depends on how accurately the remainders, and a basis built from them, can be evaluated, which is the question addressed next.

\subsection{Precision breakdown of TB construction}
\label{sec:tb-conditioning}

To examine the computation of the basis separately from any differential equation, we consider the nodal tables of a single element. We fix $d=7$ and $T=3/2$, vary the number of harmonic pairs, and place $n=8+2m$ Gauss--Lobatto--Legendre (GLL) nodes in $I$. The tables
\begin{equation}
 B_{ia}=\phi_a(q_i),\qquad D_{ia}=\phi'_a(q_i),
\end{equation}
where $\phi_a$ is the cardinal function of node $a$ and $q_i$ are 40 Gauss points, map nodal data to values and first derivatives of the field; they are precisely the quantities that enter the assembly of a weak form. Because these tables are determined by the space and the nodes alone, any two constructions of $X_T$ can be compared entry by entry, and we compare them with references computed independently in 80-digit arithmetic.

\begin{figure}[!htb]
\centering
\includegraphics[width=\linewidth]{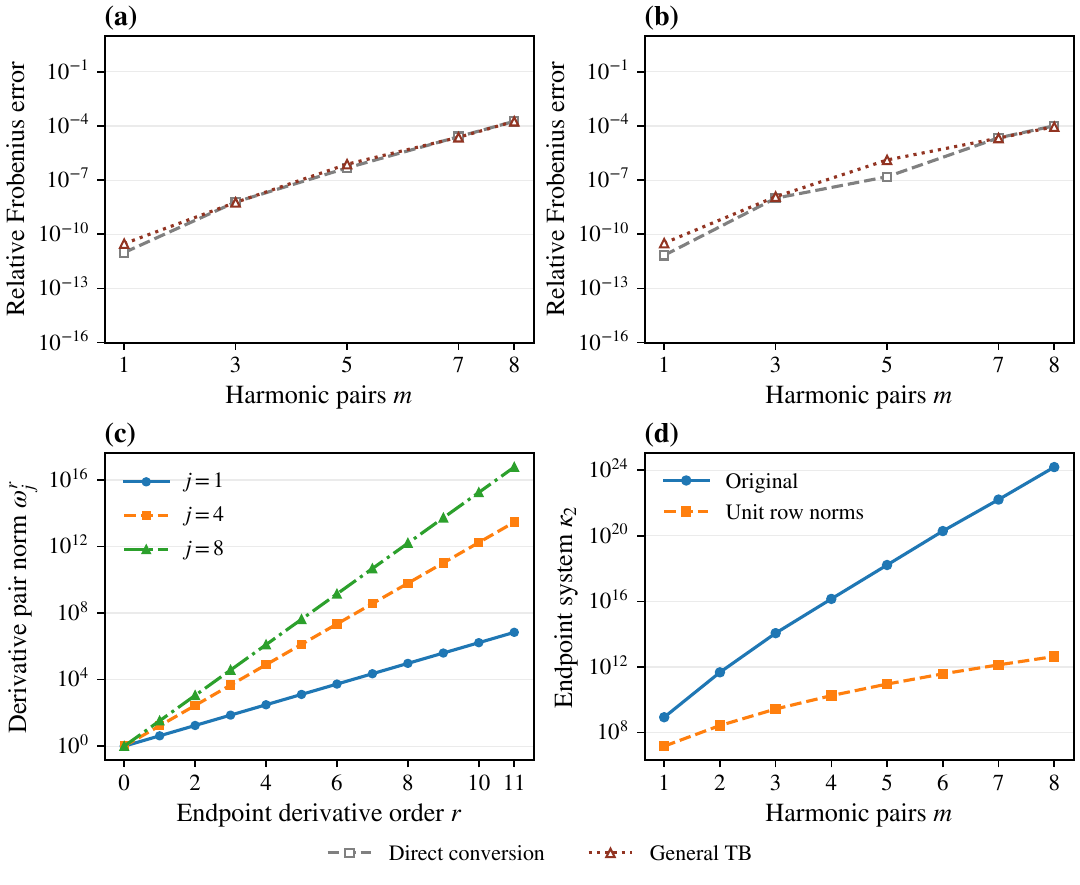}
\caption{Loss of accuracy in the general TB construction ($d=7$, $T=1.5$). (a) Value errors and (b) first-derivative errors of the nodal tables obtained by direct conversion from the generators and by the general TB construction, at 40 Gauss points against 80-digit references. (c) Endpoint derivative scales for three of eight harmonic pairs. (d) Two-norm condition number of the endpoint conversion system before and after row normalization, for endpoint derivative orders zero through $n/2-1$ at each end, with polynomial columns $\xi^k/k!$.}
\label{fig:tb-endpoint-conditioning}
\end{figure}

Figure~\ref{fig:tb-endpoint-conditioning}(a,b) shows that tables computed in double precision lose accuracy steadily as harmonic pairs are added. With eight pairs, the general TB construction of Speleers~\cite{speleers1020}, converted to nodal coordinates, has relative errors of order $10^{-4}$ in both values and first derivatives, and conversion directly from the polynomial and harmonic generators fares no better. Two features of the enriched space account for this loss.

The first is that the information carried by a new harmonic is small compared with the harmonic itself. By Section~\ref{sec:lifting}, a harmonic contributes only through its remainder, and for low frequencies most of the harmonic is already captured by the polynomials. For the space considered here, the part of the first harmonic outside $\mathbb P_7$ is smaller than the harmonic itself by a factor of about $2.5\times10^4$, and even for the fourth harmonic it carries less than half of the norm. Computing the first remainder as a difference of two nearly equal functions therefore discards about four significant digits before any further operation. The general TB construction does not form this difference explicitly, but it meets the same difficulty in another form. It determines the basis coefficients from values and derivatives of the generators at the two endpoints, where the derivatives of order $r$ of the $j$th harmonic pair grow like $\omega_j^r$. These scales separate rapidly with frequency and derivative order (Fig.~\ref{fig:tb-endpoint-conditioning}(c)). As a result, the condition number of the endpoint conversion system grows from about $10^9$ for one harmonic pair to about $10^{24}$ for eight, and normalizing each endpoint equation still leaves about $10^{12}$ (Fig.~\ref{fig:tb-endpoint-conditioning}(d)). In both routes, a small component of the generators must be recovered from data dominated by their polynomial part.

The second feature is that accurately computed remainders need not yield a well-conditioned basis, because the remainders of harmonics with the same parity are nearly parallel. Table~\ref{tab:tail-conditioning} quantifies this for the Legendre coefficients of the even and odd remainders, with each remainder normalized to unit norm. The condition numbers of these coefficient blocks grow from one for a single harmonic pair to about $10^8$ for eight. The near dependence carries over to the nodal basis. The cardinal functions are obtained by inverting the matrix $W$ of modal functions evaluated at the nodes, and when the modal functions are the normalized remainders themselves, this matrix inherits the conditioning of the coefficient blocks.

\begin{table}[!htb]
\centering
\caption{Two-norm condition numbers of the column-normalized Legendre coefficient blocks of the even and odd harmonic remainders, and of the nodal matrix $W$ formed from the first eight orthonormal shifted Legendre polynomials $L_0,\ldots,L_7$ (Section~\ref{sec:stable-tails}) and these normalized remainders without orthogonalization ($d=7$, $T=3/2$, Legendre degrees $k\leq63$, $n=8+2m$ GLL nodes). Computed in 60-digit arithmetic.}
\label{tab:tail-conditioning}
\small
\begin{tabular}{@{}rrrrr@{}}
\hline
$m$ & $n$ & Even block & Odd block & $W$ \\
\hline
1 & 10 & 1.00 & 1.00 & 4.26 \\
2 & 12 & 49.1 & 61.2 & 103 \\
3 & 14 & $1.05\times10^{3}$ & $1.59\times10^{3}$ & $2.25\times10^{3}$ \\
4 & 16 & $1.40\times10^{4}$ & $2.52\times10^{4}$ & $3.13\times10^{4}$ \\
5 & 18 & $1.38\times10^{5}$ & $2.90\times10^{5}$ & $3.26\times10^{5}$ \\
6 & 20 & $1.04\times10^{6}$ & $2.61\times10^{6}$ & $2.76\times10^{6}$ \\
7 & 22 & $6.98\times10^{6}$ & $1.94\times10^{7}$ & $2.09\times10^{7}$ \\
8 & 24 & $4.18\times10^{7}$ & $1.31\times10^{8}$ & $1.44\times10^{8}$ \\
\hline
\end{tabular}
\end{table}

For a single harmonic pair, Speleers~\cite{speleers1020} uses scaled Taylor series to build the corresponding basis functions when the frequency parameter is close to zero, and the second difficulty does not arise for one pair. For the particular spaces of a constant combined with several integer multiples of one frequency, Speleers~\cite{speleers1020} also gives a dedicated recurrence. The spaces considered here instead keep a polynomial part of high degree and add several harmonic pairs. With several frequencies both difficulties must be addressed, and the construction in the next subsection treats them in turn.

\subsection{Stable construction}
\label{sec:stable-tails}

The construction addresses the two difficulties of Section~\ref{sec:tb-conditioning} in turn. It first computes the Legendre coefficients of each remainder analytically, so that no remainder is obtained by cancellation. It then orthonormalizes the remainders of each parity, which makes the modal basis well conditioned, and finally converts this basis to nodal coordinates.

The remainders have a closed-form Legendre expansion. In the centred coordinate $s=2\xi-1$, a shift of phase turns each harmonic pair into a cosine and a sine of $s$ with frequency $\alpha_j=\pi j/T$. Expanding in the orthonormal shifted Legendre polynomials $L_k(\xi)=\sqrt{2k+1}\,P_k(s)$, where $P_k$ is the degree-$k$ Legendre polynomial on $[-1,1]$, then gives the plane-wave expansion
\begin{equation}
 e^{\mathrm i\alpha_j s}
   =\sum_{k=0}^{\infty}\mathrm i^k\sqrt{2k+1}\,
       \mathrm j_k(\alpha_j)L_k(\xi),
 \label{eq:bspf-harmonic-coeff}
\end{equation}
in which $\mathrm j_k$ denotes the spherical Bessel function of the first kind. Projection onto $\mathbb P_d$ keeps the first $d+1$ terms of this series. The remainder of a harmonic is therefore the rest of the series, and its coefficients can be read off directly instead of being computed as a difference. Separating real and imaginary parts, we collect the coefficients of the cosine and sine remainders in two tail matrices,
\begin{equation}
 \begin{aligned}
 A^{c}_{kj}&=(-1)^{k/2}\sqrt{2k+1}\,\mathrm j_k(\alpha_j), && k\ \text{even},\\
 A^{s}_{kj}&=(-1)^{(k-1)/2}\sqrt{2k+1}\,\mathrm j_k(\alpha_j), && k\ \text{odd},
 \end{aligned}
 \label{eq:tail-matrices}
\end{equation}
with rows $d<k\leq k_{\max}$. Cosine remainders occupy only even degrees and sine remainders only odd degrees, so the two blocks are independent. Every entry is evaluated directly, and a small remainder therefore keeps its full relative accuracy.

The expansion must be truncated, and its coefficients must be evaluated accurately where they are small. Once the degree exceeds the frequency, the coefficients decay faster than geometrically, because the standard bound on Bessel functions of the first kind gives
\begin{equation}
 |\mathrm j_k(x)|\leq\frac{x^k}{(2k+1)!!},\qquad x\geq0 .
\end{equation}
Since both values and first derivatives enter the weak form, we weight each neglected coefficient by the maximum on the reference interval of the corresponding Legendre polynomial and of its derivative, and truncate once these weighted terms fall below unit roundoff relative to the norm of the remainder. With $T=3/2$ and $d=7$ this requires degree 37 for four harmonic pairs and degree 52 for eight; we retain degrees up to 63 at all orders. In the range where the coefficients decay, the familiar upward recurrence for the spherical Bessel functions is unstable: for the lowest frequency it has lost all accuracy by degree 20. We evaluate them with the \texttt{spherical\_jn} routine of SciPy, whose relative error, measured against 50-digit values, stays below $6\times10^{-14}$ for every coefficient used here.

The second step removes the near dependence among the remainders. Let $A$ be one of the two tail matrices and $S$ the diagonal matrix of its column norms. We compute the thin QR factorization
\begin{equation}
 AS^{-1}=QR .
\end{equation}
Because the Legendre polynomials are orthonormal, the norm of a coefficient column equals the $L^2(I)$ norm of the remainder it represents. Scaling by $S$ therefore places all remainders on a common scale, and the factorization extracts an orthonormal set of independent combinations. The columns of $Q$, placed back in their original even or odd degrees, describe $2m$ functions that are orthonormal to one another and orthogonal to the retained polynomials. Appended to the Legendre polynomials of degree at most $d$, they form a modal basis $\{\psi_\ell\}$ of $X_T$ that is orthonormal up to truncation. A joint factorization of both blocks spans the same space; treating the parities separately simply exploits their independence. With this basis the nodal matrix of Table~\ref{tab:tail-conditioning} has condition number below 8 at every order considered, instead of values up to $1.4\times10^8$.

The final step returns to nodal coordinates. Evaluating the modal functions at the nodes $\xi_a$ and at the quadrature points $q_\alpha$, we form
\begin{equation}
 W_{a\ell}=\psi_\ell(\xi_a),\quad WC=I_n,\qquad
 B_{\alpha a}=\sum_\ell\psi_\ell(q_\alpha)C_{\ell a},\quad
 D_{\alpha a}=\sum_\ell\psi'_\ell(q_\alpha)C_{\ell a},
\end{equation}
where $I_n$ is the $n\times n$ identity matrix. The columns of $C$ define the cardinal functions, and $B$ and $D$ contain their values and first derivatives. Both tables are obtained from the same Legendre expansion, so the weak form uses values and derivatives of one basis. They depend only on the reference space, the nodes and the quadrature rule, and are computed once for all elements and loads. In exact arithmetic they coincide with the tables of any other construction of $X_T$ at the same nodes, including the TB construction; only the numerical route differs.

\begin{figure}[!htb]
\centering
\includegraphics[width=\linewidth]{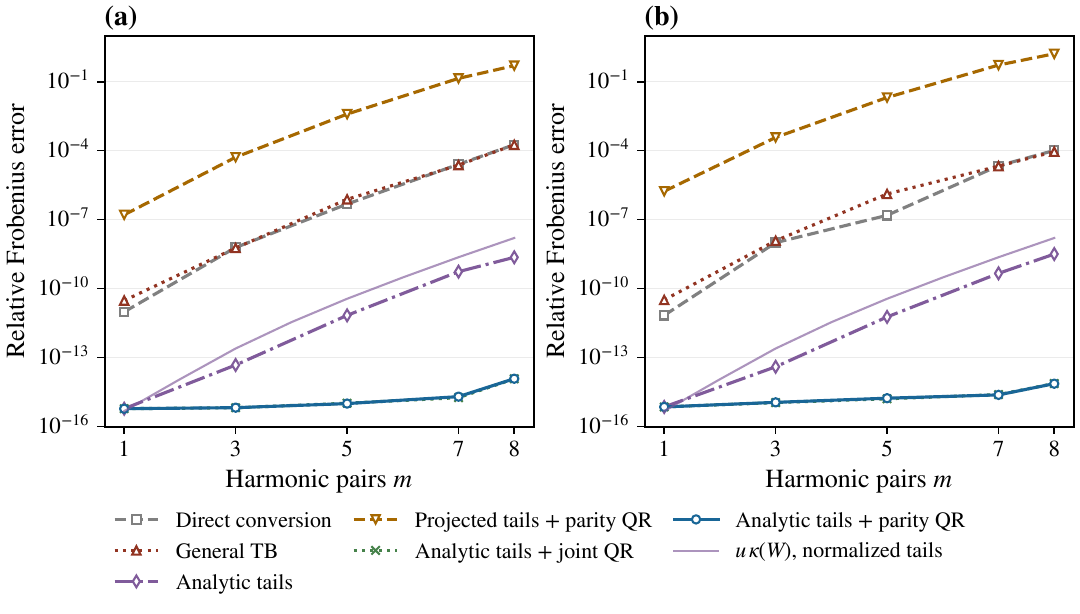}
\caption{Nodal tables of the stable construction and of intermediate variants in the same enriched space ($d=7$, $T=1.5$), at 40 Gauss points against 80-digit references. (a) Values. (b) First derivatives. The thin line is $u\,\kappa(W)$ for the matrix $W$ formed from column-normalized remainders without orthogonalization (Table~\ref{tab:tail-conditioning}). Direct conversion and general TB repeat Fig.~\ref{fig:tb-endpoint-conditioning}(a,b).}
\label{fig:bspf-verification}
\end{figure}

Figure~\ref{fig:bspf-verification} shows that each step removes the difficulty it targets. With eight harmonic pairs the full construction reproduces the 80-digit reference tables to about $10^{-14}$, whether the two parity blocks are factorized separately or jointly. Omitting the orthonormalization while keeping the analytic remainders removes the loss of the general construction, but leaves a derivative error of $3\times10^{-9}$. As harmonic pairs are added, this error follows the product $u\,\kappa(W)$ of the unit roundoff $u$ and the two-norm condition number $\kappa(W)$ of the nodal matrix in Table~\ref{tab:tail-conditioning}, staying a factor of five to six below it, as expected if it arises in the nodal conversion. Keeping the orthonormalization but computing the remainders by Gauss quadrature has the opposite effect. The tables then differ from the references by an amount of order one at eight pairs, because cancellation alters the functions that the remainders represent. Since values and derivatives are still taken from the same perturbed functions, the consequences for a Galerkin solution are much milder than these table errors suggest. Section~\ref{sec:poisson} examines this on a curved element.

\subsection{Conforming Galerkin discretization on curved elements}
\label{sec:poisson-formulation}

It remains to assemble the one-dimensional liftings into a conforming discretization on meshes of curved quadrilaterals. Each element $K$ is the image of the reference square under a regular map $F_K$, and the tensor-product lifting acts on the array of nodal values of the element (Fig.~\ref{fig:galerkin-schematic}(b)). Conformity requires that two elements sharing an edge induce the same trace on it. Along an edge the lifted field is simply the one-dimensional lifting of the nodal values on that edge, so it suffices that both elements see the same values in the same physical order, even when their local edge coordinates run in opposite directions. We use nodes that are symmetric about the midpoint and include both endpoints. Reflecting the reference interval maps the polynomials and each harmonic pair into themselves and reverses the order of the nodes, and the uniqueness in Theorem~\ref{prop:lifting} then shows that the lifting commutes with reflection,
\begin{equation}
 R\mathcal L_T=\mathcal L_TJ,\qquad (Rv)(\xi)=v(1-\xi),
\end{equation}
where $J$ reverses the order of the nodal values. Neighbouring elements that parametrize a common edge identically up to reversal therefore produce identical traces once their edge nodes are shared in physical order (Fig.~\ref{fig:galerkin-schematic}(c)).

\input{figures/galerkin-schematic}

The global lift $\mathcal L_{h,T}$ gathers the nodal values of each element, applies the tensor-product lifting and maps the result to physical coordinates. Its range is the conforming space
\begin{equation}
 V_T=\{v\in H^1(\Omega):\ v\circ F_K\in X_T\otimes X_T\ \text{for every element } K\}.
\end{equation}
On each element, the field and its reference derivatives at the quadrature points follow from the one-dimensional tables alone,
\begin{equation}
 \widehat p_K(\xi,\eta)=\sum_{a,b=1}^n U^K_{ab}\phi_a(\xi)\phi_b(\eta),\qquad
 \begin{aligned}
 (\partial_\xi\widehat p_K)_q&=D U^K B^{\mathsf T},\\
 (\partial_\eta\widehat p_K)_q&=B U^K D^{\mathsf T},
 \end{aligned}
 \label{eq:bspf-local-field}
\end{equation}
where $U^K$ holds the nodal values of the element and the values themselves are $BU^KB^{\mathsf T}$. The physical gradient follows with the inverse transpose of the Jacobian $J_K$ of $F_K$.

We consider the Poisson and Helmholtz problems
\begin{equation}
 -\Delta p-k^2p=f\ \ \text{in }\Omega,\qquad
 p=g_D\ \ \text{on }\Gamma_D,\qquad
 \partial_\nu p=g_N\ \ \text{on }\Gamma_N,
\end{equation}
on a connected domain, where $\nu$ is the outward normal and either part of the boundary may be empty. The Poisson problem corresponds to $k=0$; for Helmholtz problems the wavenumber may be real or complex, and the discrete problem is assumed to be nonsingular. Testing with functions in $V_T$ that vanish on the Dirichlet boundary gives the weak form
\begin{equation}
 a_k(p,v)=\int_\Omega\bigl(\nabla p\cdot\overline{\nabla v}-k^2p\,\bar v\bigr)\,dx
 =\int_\Omega f\bar v\,dx+\int_{\Gamma_N}g_N\bar v\,ds .
\end{equation}
Evaluating it by quadrature, denoted $a_{k,Q}$, with the tables $B$ and $D$ for both trial and test functions, defines the assembled matrix $H_T(k)$ for nodal coefficient vectors $U$ and $V$,
\begin{equation}
 V^* H_T(k)U=a_{k,Q}(\mathcal L_{h,T}U,\mathcal L_{h,T}V),
 \qquad H_T(k)=A_T-k^2M_T ,
 \label{eq:lift-galerkin}
\end{equation}
in which $A_T$ and $M_T$ are the stiffness and mass matrices.

In the applications the data are available only as samples. Samples given at the quadrature points enter the load directly. Equispaced samples in the volume or on the boundary are first reconstructed at the quadrature points by local barycentric interpolation~\cite{berrut2004barycentric}, and a sampled Cartesian gradient is projected onto the physical outward normal after reconstruction. Prescribing the Dirichlet nodal values and eliminating them leaves the system
\begin{equation}
  H_T(k)_{FF}P_F=b_F-H_T(k)_{F\mathcal D}G_D
  \label{eq:bspf-sampled-load}
\end{equation}
for the free coefficients, where $b$ is the weak load, $G_D$ the prescribed nodal trace, and $F$ and $\mathcal D$ index the free and prescribed coefficients. For the pure Neumann Poisson problem the reconstructed data need not satisfy the compatibility condition exactly. We restore discrete flux balance by subtracting from the reconstructed source a constant equal to the total discrete flux divided by the area of the domain, fix one nodal value, and remove the area mean when evaluating errors.

Because the applications solve many loads with the same operator, the solve is prepared once. Splitting the free coefficients into element interiors and the mesh skeleton and eliminating the invertible interior blocks gives a Schur complement on the skeleton,
\begin{equation}
 S_e=H_{ee}-H_{ei}H_{ii}^{-1}H_{ie},\qquad
 S_eP_e=r_e-H_{ei}H_{ii}^{-1}r_i,\qquad
 P_i=H_{ii}^{-1}(r_i-H_{ie}P_e),
\end{equation}
where the subscripts $i$ and $e$ denote interior and skeleton coefficients and $r$ is the reduced right-hand side. For a fixed mesh, space, boundary partition and wavenumber, the interior factors and the Schur complement are computed once and reused for every load. The nodal lifting itself does not depend on the wavenumber; the operator-dependent extension from the skeleton into the interiors appears only after assembly. Table~\ref{tab:bspf-algorithm} summarizes the offline and online procedure.

\begin{table}[!htb]
\centering
\caption{OLR nodal lifting and solution of Poisson and Helmholtz problems on a curved mesh. Here $J_K$ is the Jacobian of $F_K$, $\Phi_a$ is the global nodal basis function of degree of freedom $a$, and $Q_\Omega$ and $Q_{\Gamma_N}$ denote the volume and Neumann-boundary quadrature rules.}
\label{tab:bspf-algorithm}
\small
\renewcommand{\arraystretch}{1.12}
\begin{tabular}{@{}r@{\quad}p{.91\linewidth}@{}}
\hline
\multicolumn{2}{@{}p{\linewidth}@{}}{\textbf{Input} Mesh maps $F_K$, boundary sets $(\Gamma_D,\Gamma_N)$, $k$, $m$, quadrature rules, sample locations and load vectors $y^{(s)}=(f,g_D,g_N)^{(s)}$.} \\
\multicolumn{2}{@{}p{\linewidth}@{}}{\textbf{Output} Nodal coefficients $P^{(s)}$ and pressure $p_h^{(s)}$ for each load.} \\
\hline
\multicolumn{2}{@{}p{\linewidth}@{}}{\textbf{Offline preprocessing}} \\
1 & Choose the Legendre cutoff $k_{\max}$ from the coefficient bound (Section~\ref{sec:stable-tails}). $(d,T)\gets(7,3/2),\quad n\gets d+1+2m,\quad (\xi_a)_{a=1}^n\gets\mathrm{GLL}(n)$. \\
2 & For $j=1,\ldots,m$, extract the cosine and sine tails of degrees $d+1,\ldots,k_{\max}$ by Eq.~\eqref{eq:bspf-harmonic-coeff}. \\
3 & $\psi\gets(L_0,\ldots,L_d,Q_{\rm even},Q_{\rm odd})$ from separate thin QR of the normalized tails. \\
4 & $W_{a\ell}\gets\psi_\ell(\xi_a),\quad C\gets\mathrm{solve}(W,I_n),\quad B\gets\psi(q)C,\quad D\gets\psi^\prime(q)C$. \\
5 & Identify shared edge nodes in physical order to construct the gather maps $R_K$. \\
6 & \textbf{for each} element $K$ \textbf{do} \\
7 & \hspace*{1em}$(A_K,M_K)\gets$ stiffness and mass by quadrature with $B,D,J_K$. \\
8 & $H\gets\sum_K R_K^{\mathsf T}(A_K-k^2 M_K)R_K$. \\
9 & $\mathcal D\gets$ Dirichlet nodes; for pure Neumann Poisson, add one gauge node to $\mathcal D$ with value zero. \\
10 & $F\gets$ remaining nodes. Prepare a preconditioner for $H_{FF}$ or factor its interior blocks and trace Schur complement $S_e$. \\
\hline
\multicolumn{2}{@{}p{\linewidth}@{}}{\textbf{Online solve}} \\
11 & \textbf{for each} sampled load $y^{(s)}$ \textbf{do} \\
12 & \hspace*{1em}Reconstruct $(\tilde f,\tilde g_N)$ at quadrature points and $G_D$ at prescribed nodes (gauge value zero). \\
13 & \hspace*{1em}\textbf{if} $k=0$ and $\Gamma_D=\varnothing$ \textbf{then} \\
14 & \hspace*{2em}$\tilde f\gets\tilde f-[Q_\Omega(\tilde f)+Q_{\Gamma_N}(\tilde g_N)]/Q_\Omega(1)$. \\
15 & \hspace*{1em}$b_a\gets Q_\Omega(\tilde f\Phi_a)+Q_{\Gamma_N}(\tilde g_N\Phi_a),\quad r\gets b_F-H_{F\mathcal D}G_D$. \\
16 & \hspace*{1em}Solve $H_{FF}P_F=r$ with the prepared solver; for condensation, solve for $P_e$ and recover $P_i=H_{ii}^{-1}(r_i-H_{ie}P_e)$. \\
17 & \hspace*{1em}$P^{(s)}_F\gets P_F,\quad P^{(s)}_{\mathcal D}\gets G_D,\quad p_h^{(s)}\gets\mathcal L_{h,T}P^{(s)}$. \\
\hline
\end{tabular}
\end{table}

%% file: figures/galerkin-schematic.tex
\begin{figure}[!htb]
\centering
\begin{tikzpicture}[
  x=1cm,y=1cm,font=\normalsize,
  panel/.style={anchor=west,font=\normalsize\bfseries,inner sep=0pt},
  note/.style={font=\small,inner sep=2pt},
  axis/.style={->,thin,draw=black!65},
  mesh/.style={thin,draw=teal!70!black},
  boundary/.style={semithick,draw=teal!65!black},
  trace/.style={very thick,draw=orange!80!black},
  operation/.style={draw=teal!65!black,fill=teal!6,rounded corners=1pt,
                    minimum height=.68cm,align=center,font=\small}
]
\begin{scope}
  \node[panel] at (0,2.9) {(a)};
  \draw[axis] (.36,1.48) -- (5.72,1.48) node[right,note] {$\xi$};
  \begin{scope}[shift={(.56,1.48)},x=4.79cm,y=.94cm]
    \draw[teal!65!black,thick,domain=0:1,samples=81]
      plot (\x,{sin(240*(\x-.5))});
    \draw[black!75,semithick,densely dashed] (0,-.8660254) -- (1,.8660254);
    \foreach \x/\v in {0/-.8660254,.5/0,1/.8660254}
      \fill (\x,\v) circle[radius=1.8pt];
  \end{scope}
  \node[note,above] at (.56,1.5) {$0$};
  \node[note,below] at (5.35,1.46) {$1$};
  \draw[black!75,semithick,densely dashed] (1.05,.10)--(1.63,.10);
  \node[note,right] at (1.68,.10) {$\mathcal L_{\rm SEM}u$};
  \draw[teal!65!black,thick] (3.20,.10)--(3.78,.10);
  \node[note,right] at (3.83,.10) {$\mathcal L_T u$};
\end{scope}

\begin{scope}[shift={(6.65,0)}]
  \node[panel] at (0,2.9) {(b)};
  \begin{scope}[shift={(.28,.67)},x=1.52cm,y=1.52cm]
    \foreach \t in {.25,.5,.75} {
      \draw[mesh] (\t,0)--(\t,1) (0,\t)--(1,\t);
    }
    \draw[boundary] (0,0) rectangle (1,1);
  \end{scope}
  \draw[axis] (2.1,1.48) -- node[note,above] {$F_K$} (3.17,1.48);
  \begin{scope}[shift={(3.4,.57)},
      declare function={px(\u,\v)=1.72*\u+.22*\v+.15*sin(180*\v);
                        py(\u,\v)=1.35*\v+.3*\u+.20*sin(180*\u);}]
    \foreach \t in {0,.25,.5,.75,1} {
      \draw[mesh,domain=0:1,samples=22] plot ({px(\x,\t)},{py(\x,\t)});
      \draw[mesh,domain=0:1,samples=22] plot ({px(\t,\x)},{py(\t,\x)});
    }
  \end{scope}
  \node[note] at (1.04,.13) {$\widehat K=I^2$};
  \node[note] at (4.43,.13) {physical element $K$};
\end{scope}

\begin{scope}[shift={(0,-3.65)}]
  \node[panel] at (0,2.9) {(c)};
  \fill[teal!6] (.55,.68)--(2.7,.53) .. controls (3.1,.93) and (3.1,1.71) ..
    (2.74,2.16)--(.72,2.29)--cycle;
  \fill[teal!12] (2.7,.53) .. controls (3.1,.93) and (3.1,1.71) ..
    (2.74,2.16)--(5.4,2.04)--(5.22,.83)--cycle;
  \draw[boundary] (2.7,.53)--(.55,.68)--(.72,2.29)--(2.74,2.16)
    --(5.4,2.04)--(5.22,.83)--cycle;
  \draw[trace] (2.7,.53) .. controls (3.1,.93) and (3.1,1.71) .. (2.74,2.16)
    foreach \t in {0,.25,.5,.75,1} {node[pos=\t,circle,fill=orange!80!black,
        inner sep=1.55pt] {}};
  \node at (1.35,1.45) {$K^-$};
  \node at (4.58,1.45) {$K^+$};
  \draw[axis] (2.28,.91)--(2.28,1.83) node[midway,left,note] {$s^-$};
  \draw[axis] (3.55,1.83)--(3.55,.91) node[midway,right,note] {$s^+$};
  \node[note] at (2.94,.10) {$v^-(s)=v^+(1-s)$};
\end{scope}

\begin{scope}[shift={(6.65,-3.65)}]
  \node[panel] at (0,2.9) {(d)};
  \node[operation] (gather) at (.90,1.83) {Gather\\$R_K$};
  \node[operation] (element) at (2.86,1.83) {Apply\\$A_K$};
  \node[operation] (scatter) at (4.99,1.83) {Sum\\$R_K^{\mathsf T}$};
  \draw[axis] (gather)--(element);
  \draw[axis] (element)--(scatter);
  \node at (2.94,.90) {$A u=\sum_K R_K^{\mathsf T} A_K R_K u$};
  \node[note] at (2.94,.10) {Solve by PCG or static condensation.};
\end{scope}
\end{tikzpicture}
\caption{Construction of the conforming OLR discretization. In (a), the same three nodal values lift to $\sqrt{3}(\xi-1/2)$ in $\mathbb P_2$ and to $\sin(2\pi(\xi-1/2)/T)$ in $X_T$ for $d=0$, $m=1$ and $T=3/2$. The image of a reference grid shows the element map (b). The marked nodes carry a single trace even when the local edge coordinates run in opposite directions (c). In each matrix-free operator application, $R_K$ gathers the global coefficients on element $K$, $A_K$ applies the local stiffness operator, and $R_K^{\mathsf T}$ sums the contributions at shared degrees of freedom (d).}
\label{fig:galerkin-schematic}
\end{figure}
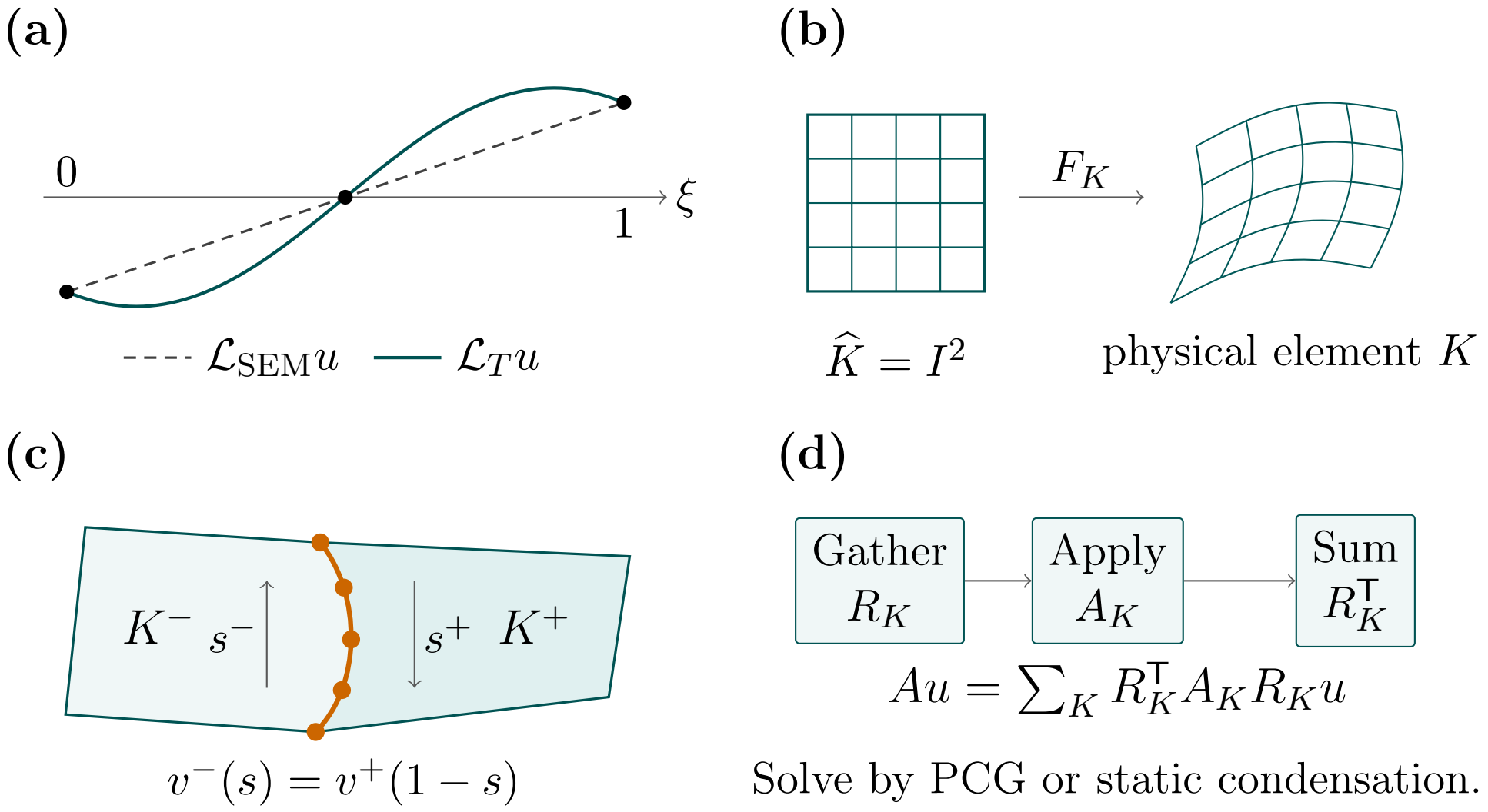

%% file: sections/poisson.tex
\section{Construction error in Galerkin solutions}
\label{sec:poisson}

Section~\ref{sec:formulation} showed that the general construction loses accuracy already in the nodal tables. We now ask when this loss matters for a Galerkin solution. The error of a computed pressure combines several contributions: the approximation error of the space, the error in the nodal tables, the error made in reconstructing sampled data, and the error of the linear solver. The three experiments in this section introduce these contributions one at a time. On a single curved element with an exact discrete reference, only the construction of the basis can cause a difference (Section~\ref{sec:annular}). On the square, a best approximation measures what each space can attain, and varying the sampling density exposes the data error (Section~\ref{sec:square-recovery}). On a multiply connected curved domain with a corner and five interior holes, all contributions act together on a curved mesh, and we also compare the cost of reaching prescribed accuracies (Section~\ref{sec:five-holes}).

Throughout, TB and OLR use the same space, degree-seven polynomials enriched with the same harmonic pairs of period $3/2$ in each reference direction, so that they differ only in how the basis is computed. The TB basis is evaluated in double precision with the general routine of Speleers~\cite{speleers1020} and converted to the same GLL coordinates as OLR. The polynomial spectral element (SEM) of equal dimension serves as the baseline; without harmonic pairs, all three methods reduce to the same degree-seven space. Where data are supplied as equispaced samples, we reconstruct them by local interpolation on 16 adjacent samples in each reference direction. All wall-clock times were measured on a single CPU thread of an Apple M2 Pro with 32~GiB of unified memory.

\subsection{Construction error on a single curved element}
\label{sec:annular}

\begin{figure}[!htb]
\centering
\includegraphics[width=\linewidth]{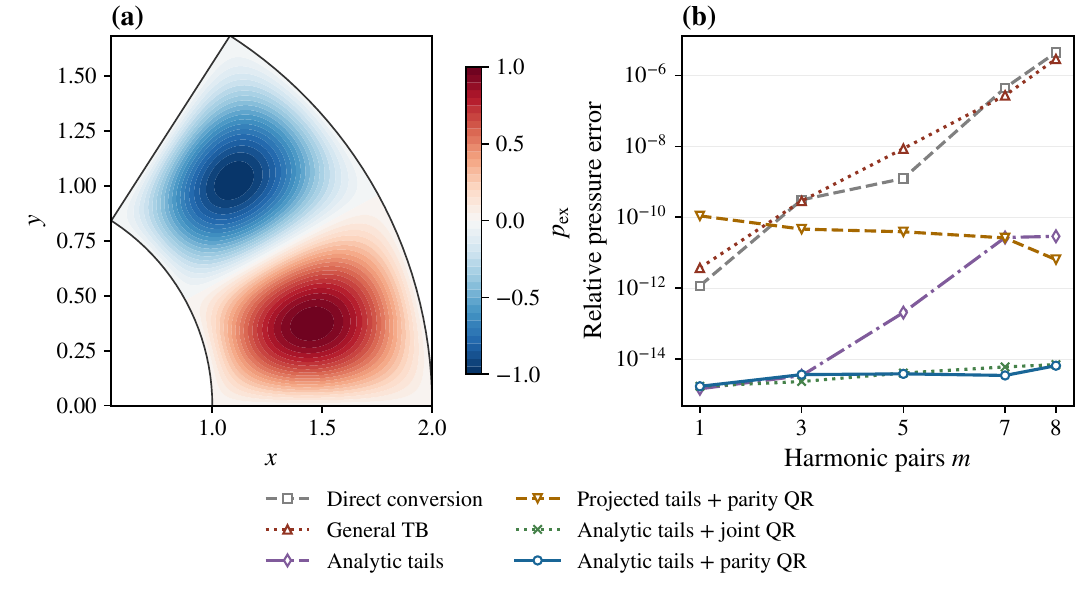}
\caption{Same-space ablation of double-precision nodal constructions on the annular sector, compared with an 80-digit reference for the same discrete space at each $n$. Panel (a) shows the manufactured pressure on the physical element. Panel (b) shows the relative physical $L^2$ difference from the reference discrete pressure.}
\label{fig:same-space}
\end{figure}

The first experiment carries the comparison of Section~\ref{sec:stable-tails} from the nodal tables to a Galerkin solution. A single curved element covers an annular sector, obtained from the reference square through polar coordinates with radius between one and two. We prescribe the manufactured pressure $p_{\rm ex}=\sin(\pi s)\sin(2\pi t)$ in the reference coordinates $(s,t)$ (Fig.~\ref{fig:same-space}(a)), with homogeneous Dirichlet data on all four edges, and integrate the corresponding source with 40 Gauss points per direction. Because the source is integrated rather than sampled, the space, nodes, quadrature, weak form and solver are identical for all constructions.

The reference is the discrete pressure of the same Galerkin problem, computed in 80-digit arithmetic for one, three, five, seven and eight harmonic pairs. Any difference from it is therefore caused by the computation of the basis and not by the approximation error of the space. We computed the reference in two independent coordinate systems, shifted Legendre polynomials with centred harmonics and monomials with uncentred harmonics, and the two agree to about 72 digits. An independent endpoint construction of the normalized TB basis, also carried out in 80-digit arithmetic, reproduces the reference tables at every order. The TB construction is thus exact in principle, and the experiment tests only its evaluation in double precision.

Figure~\ref{fig:same-space}(b) shows that the pressure inherits the behaviour of the nodal tables. Both the general TB construction and direct conversion from the generators lose roughly an order of magnitude per added harmonic pair, and with eight pairs they differ from the reference by a few parts in $10^{6}$. Computing the remainders analytically without orthonormalizing them reduces this difference to about $3\times10^{-11}$. The full construction stays below $10^{-14}$ at every order, whether the two parity blocks are factorized separately or jointly.

The remaining variant answers the question left open in Section~\ref{sec:stable-tails}. Remainders computed by numerical projection give nodal tables that differ from the references by up to order one, yet the corresponding pressure differs from the reference by only about $10^{-11}$. The projection errors change the functions that the remainders represent, but the resulting basis is still evaluated consistently and converted to nodal coordinates in a well-conditioned way. The Galerkin solution is then an accurate solution in a slightly perturbed space. Omitting the orthonormalization fails in the opposite way. The remainders are then exact, but the conversion amplifies rounding errors until the computed cardinal functions no longer take the values one and zero at the nodes to working precision; with eight pairs their nodal values deviate by about $2\times10^{-9}$. Since the imposition of Dirichlet data and the continuity between elements both rest on this nodal property, the deviation enters the solution. The two steps of the construction therefore play different roles: analytic remainders keep the tables faithful to the intended space, while orthonormalization keeps the nodal property intact, and it is the latter that the Galerkin solution depends on most.

\subsection{Approximation, data and construction errors on the square}
\label{sec:square-recovery}

\begin{figure}[!htb]
\centering
\includegraphics[width=\linewidth]{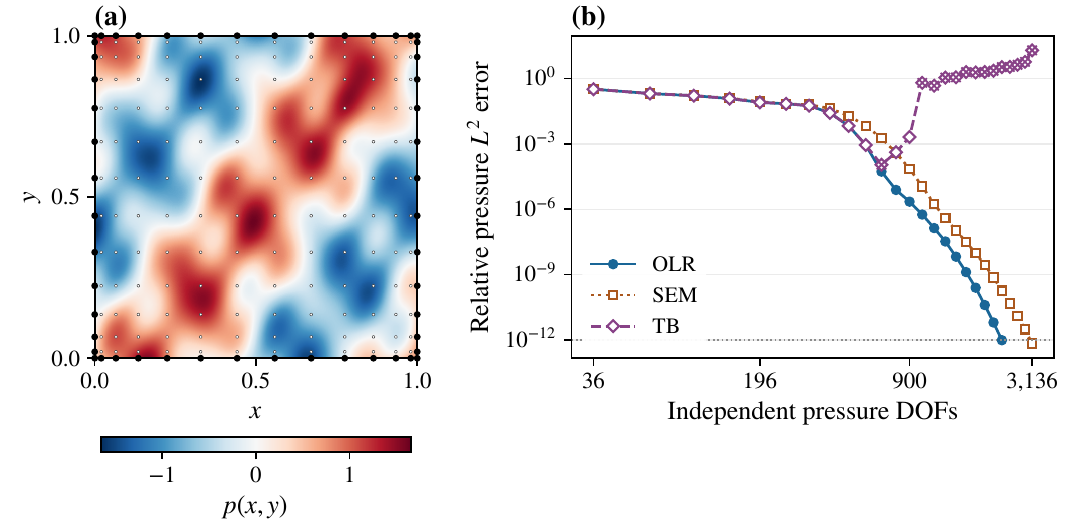}
\caption{Nonhomogeneous Dirichlet Poisson problem on the unit square. (a) Exact pressure and GLL nodes at $n=14$. Black markers on the four edges indicate prescribed pressure nodes. (b) Relative pressure $L^2$ error versus the number of free interior coefficients, $N_{\rm free}=(n-2)^2$. The horizontal dotted line marks $10^{-12}$. Crosses mark TB measurements sensitive to quadrature refinement.}
\label{fig:square-poisson}
\end{figure}

The second experiment separates the approximation error of the space from the errors introduced by the data and by the construction. A single affine element covers the unit square. The manufactured pressure, a sum of oblique waves and a localized wave packet (Fig.~\ref{fig:square-poisson}(a); the analytic expression is given in Section~S4), varies along all four edges and determines both the source and the nonhomogeneous Dirichlet data. All three methods receive the same samples, 193 per direction in the interior and 193 along each edge. They interpolate the edge data to the same GLL nodes, prescribe these nodal values and solve for the interior coefficients, and we measure
\begin{equation}
 E_p=\frac{\|p_h-p_{\rm ex}\|_{L^2(\Omega)}}{\|p_{\rm ex}\|_{L^2(\Omega)}} .
\end{equation}

To measure what each space can attain, we also compute the $L^2$-best approximation of the exact pressure with the discrete Dirichlet trace of that space. With 48 nodes per direction the best relative error is about $6\times10^{-10}$ for SEM and $5\times10^{-12}$ for OLR, so at equal dimension the enriched space is two orders of magnitude more accurate. Figure~\ref{fig:square-poisson}(b) shows that the Galerkin solutions, computed by fast diagonalization~\cite{lynch1964direct}, realize this gain. OLR first reaches $10^{-12}$ with 50 nodes per direction and SEM with 58. The TB solutions improve at first but then become sensitive to quadrature refinement, and none of the measured orders reaches the target. On the square, TB is also solved in nodal coordinates, whereas SEM and OLR use energy-orthonormal interior coordinates; this test therefore does not separate construction error from solver error on its own, which is why Section~\ref{sec:annular} holds the solver fixed.

\begin{figure}[!htb]
\centering
\includegraphics[width=\linewidth]{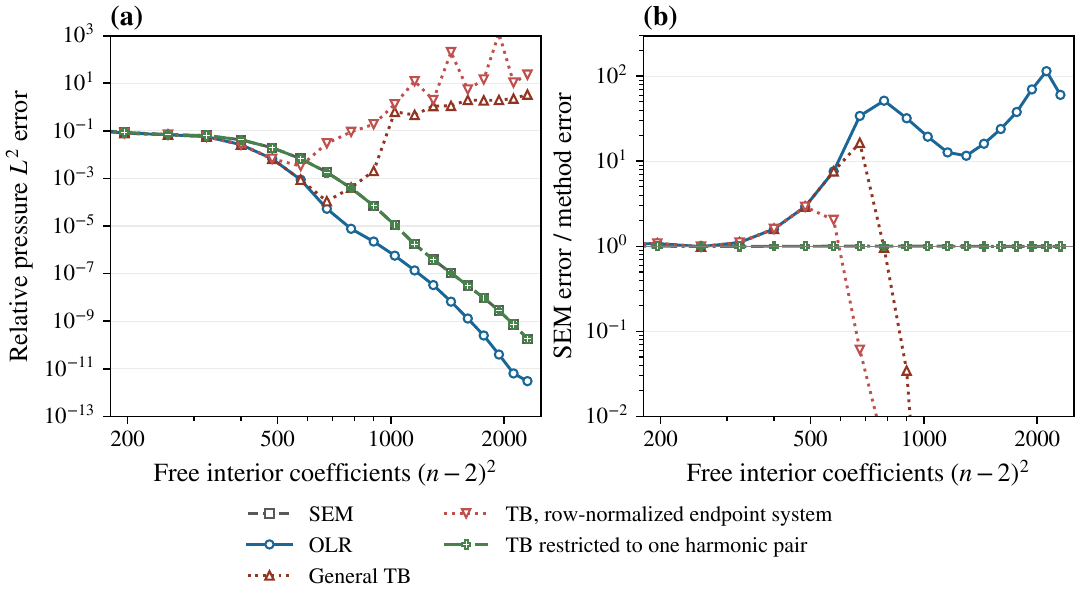}
\caption{Stabilized TB constructions on the square, all solved with the same nodal-coordinate Galerkin procedure. (a) Relative pressure $L^2$ error versus the number of free interior coefficients. (b) Ratio of the SEM error to the error of each method at equal dimension; values above one indicate a gain over SEM, and curves leaving the panel at the bottom are less accurate than SEM by more than a factor of 100. General TB uses the general routine of Speleers~\cite{speleers1020}. The restricted space keeps one harmonic pair and uses polynomials for the remaining dimension.}
\label{fig:square-stabilized}
\end{figure}

The general TB construction can be stabilized in two ways, and the square allows us to test both on the same data (Fig.~\ref{fig:square-stabilized}). The first rescales the computation without changing the space: each equation of the endpoint conversion system is normalized, as in Fig.~\ref{fig:tb-endpoint-conditioning}(d). This does not prevent the breakdown. The solution becomes less accurate than SEM at ten harmonic pairs, and its error then grows to order one, because the construction must still recover small remainders from endpoint data dominated by the polynomial part. The second avoids ill-conditioning by limiting the enrichment: one may keep the number of harmonic pairs per span small and improve accuracy by other means, such as mesh refinement. We keep a single harmonic pair, which the construction resolves accurately, and spend the remaining degrees of freedom on polynomials. This method is stable at every order, but its error cannot be distinguished from that of SEM: stability is bought by giving up the enrichment that motivated the construction. Only the construction of Section~\ref{sec:stable-tails} retains both the stability and the full gain of the enriched space. Once the enrichment becomes effective, it improves on SEM at equal dimension by factors between about 12 and 115 (Fig.~\ref{fig:square-stabilized}(b)).

The same spaces also show that an accurate trial space cannot compensate for insufficient data. Keeping the spaces fixed and reducing the input to 97 samples per direction limits both OLR and SEM to about $4\times10^{-11}$, and with 49 samples both stall near $5\times10^{-6}$. The data error then dominates, and the difference between the spaces disappears. Realizing the accuracy of the enriched space requires data sampled finely enough to resolve the source.

\input{sections/perforated-teardrop}

%% file: sections/perforated-teardrop.tex
\subsection{Pressure recovery on a multiply connected curved domain with a corner}
\label{sec:five-holes}

\begin{figure}[!htb]
\centering
\includegraphics[width=\linewidth]{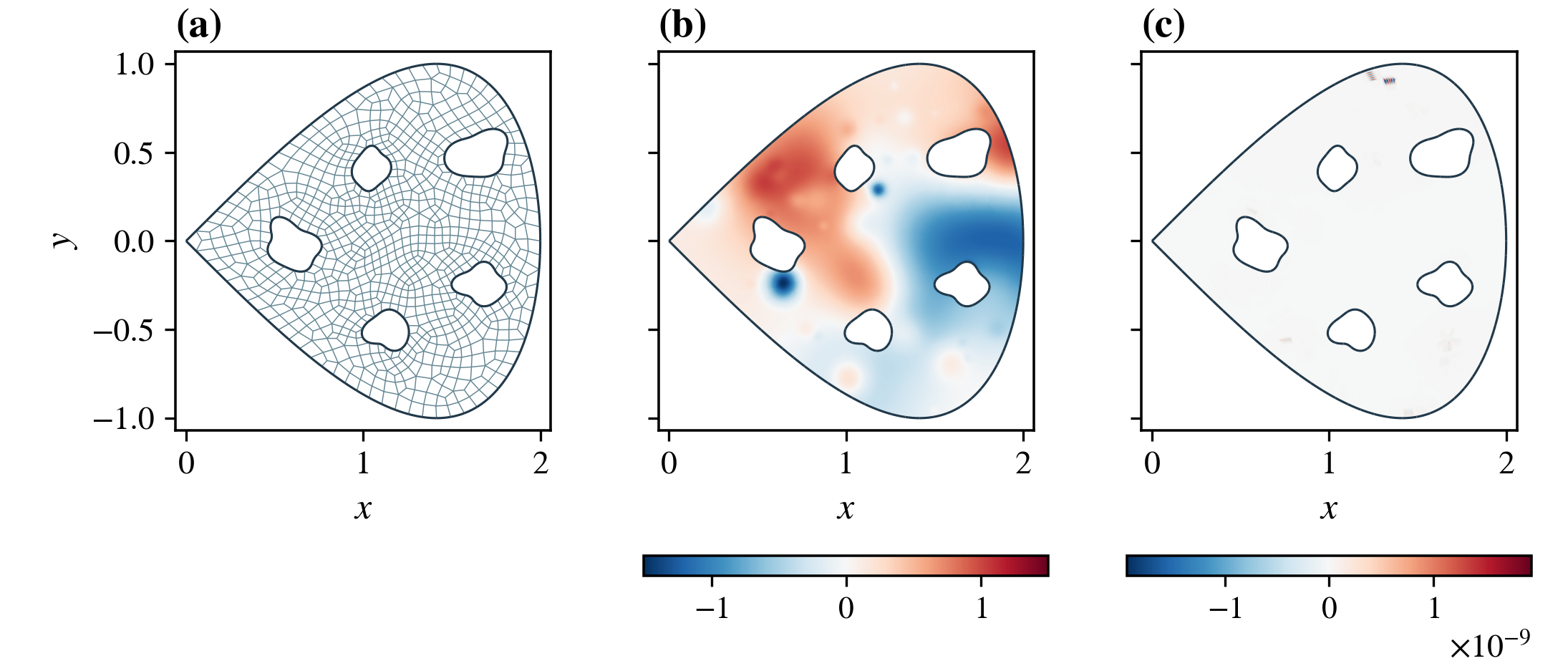}
\caption{Five-hole multiply connected curved domain with a corner. (a) Curved quadrilateral mesh; (b) mean-free OLR pressure at $n=16$; (c) signed difference from the mean-free reference pressure. The white interiors of the holes lie outside the fluid domain.}
\label{fig:five-hole-mesh}
\end{figure}

The third experiment brings all sources of error together on a curved, multiply connected mesh, and asks what the enriched space saves in computing time once its accuracy can be reached. The outer wall adopts the curved domain with a right-angle corner of Bruno and Yang~\cite[Example~5.9]{bruno2026fccorners}. We further modify this simply connected domain into a multiply connected one by removing five smooth interior holes, each with its own shape, aspect ratio and orientation (Fig.~\ref{fig:five-hole-mesh}). A single connected mesh of 813 bicubic quadrilaterals resolves all six walls, and a Bernstein bound confirms that every element map has a positive Jacobian determinant.

The reference pressure superposes 50 signed Gaussian fluctuations and the pressure deficits of three localized vortices. Its negative Laplacian serves as the source, and its normal derivative is prescribed on every wall, with the normal pointing out of the fluid. The pressure is then determined only up to a constant. We fix one nodal value in the solve and compare mean-free fields,
\begin{equation}
 E_p=\frac{\|(p_h-\bar p_h)-(p-\bar p)\|_{L^2(\Omega)}}
           {\|p-\bar p\|_{L^2(\Omega)}},\qquad
 \bar v=\frac{1}{|\Omega|}\int_\Omega v\,dx .
\end{equation}
All methods use between 12 and 24 nodes per reference direction and receive the same samples, $49\times49$ source values per element and 49 gradient values per boundary edge. To separate the nodal tables from the linear solver, every operator is solved with the preconditioner built from SEM at the same order.

\begin{figure}[!htb]
\centering
\includegraphics[width=\linewidth]{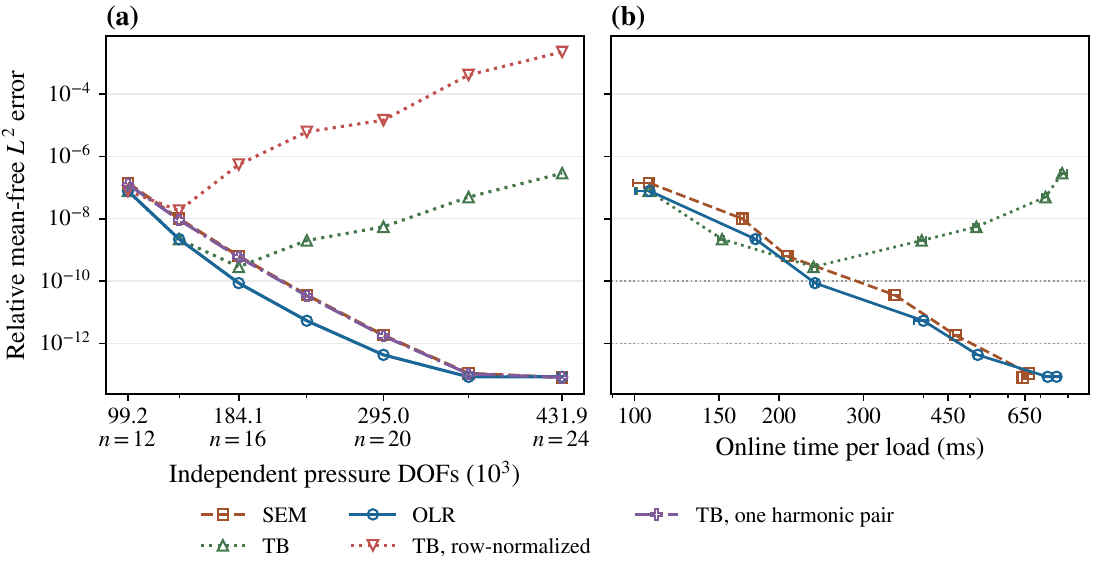}
\caption{Equal-dimensional solves on the five-hole mesh. Relative mean-free pressure $L^2$ error versus (a) independent pressure coefficients and (b) online time from load samples to pressure coefficients. Panel (a) also shows the two stabilized TB constructions of Section~\ref{sec:square-recovery}, for which only accuracy was measured. Panel (b) uses logarithmic scales on both axes. Each curve connects $n=12,14,\ldots,24$ in order of increasing $n$. In (b), each horizontal coordinate is the median of 18 online times pooled across three runs. Horizontal bars extend from the 25th to the 75th percentile. Each run comprises six interleaved measurements per configuration. At $n=24$ the timing includes the coarse initial solve and full-space correction.}
\label{fig:five-hole-convergence}
\end{figure}

Figure~\ref{fig:five-hole-convergence}(a) shows how the error decreases with the number of pressure coefficients. At the two coarsest resolutions TB and OLR give the same pressure, since their construction errors are still well below the approximation error. Beyond that point the two part ways. The TB error is smallest with four harmonic pairs, at about $3\times10^{-10}$, and grows as further pairs are added, whereas OLR continues to converge and passes both $10^{-10}$ and $10^{-12}$. SEM reaches the same targets with more coefficients. This is the behaviour that the annular sector predicts. There the construction error of TB grows by roughly an order of magnitude with each harmonic pair, while enrichment lowers the approximation error, so the two trends must cross; beyond the crossing, further enrichment makes the TB solution worse. With five and with eight pairs the TB error on the five-hole mesh is of the same order as the construction error measured on the annular sector. The accuracy attainable with TB is thus set by its construction error rather than by the space, and the construction matters only for targets below this level.

The two stabilized TB constructions of Section~\ref{sec:square-recovery} were solved on the same mesh with the same data and preconditioner, and they behave as they did on the square (Fig.~\ref{fig:five-hole-convergence}(a)). Normalizing the endpoint system does not prevent the breakdown. Its error is smallest with three harmonic pairs, at about $2\times10^{-8}$, and grows to about $2\times10^{-3}$ with eight; from three pairs on it is less accurate than both SEM and the unmodified TB construction of Speleers~\cite{speleers1020}. Keeping a single harmonic pair makes the construction stable at every order, but the error then stays within about 10\% of that of SEM, and the targets $10^{-10}$ and $10^{-12}$ are reached at the same orders as with SEM. Rescaling thus leaves the limit set by the construction error in place, and restriction removes it only by giving up exactly the savings that the enrichment was meant to provide.

Figure~\ref{fig:five-hole-convergence}(b) translates accuracy into cost. For each target we take the fastest configuration of each method that meets it and compare the online time from load samples to pressure coefficients. Over three independent runs, OLR needs 30--34\% less time than SEM at $10^{-10}$ and 22--23\% less at $10^{-12}$, and no TB configuration meets either target. At equal dimension the online time of OLR stays within about 20\% of that of SEM, so the saving comes from the smaller dimension that OLR needs to reach a target. Table~S1 in Section~S2 of the supplementary material lists the errors and online times at each order.

%% file: sections/applications.tex
\section{Physical applications}
\label{sec:applications}

In this section, we examine our OLR formulation in three different physical applications: acoustic pressure in a curved basin (Section~\ref{sec:basin-acoustics}), Landau damping in a Vlasov--Poisson plasma (Section~\ref{sec:landau}), and the shoaling of an internal solitary wave (Section~\ref{sec:shelf}). In the first two, OLR is compared with SEM and the single-pair TB construction at equal dimension on the same mesh, with the same quadrature, weak form and solver. In the third, OLR serves as the streamfunction solver of a nonhydrostatic flow model, and the resulting interface is compared with MITgcm solutions on successively refined grids.

\input{sections/acoustics}

\input{sections/landau}

\subsection{Internal solitary wave shoaling}
\label{sec:shelf}

We consider a solitary internal wave of depression propagating from deep water onto a continental shelf. Let $u$ and $w$ denote the horizontal and upward velocity components along $x$ and $z$. Under the Boussinesq approximation, we describe the two-dimensional nonhydrostatic flow in terms of the streamfunction $\psi$, vorticity $\omega=\partial_x w-\partial_z u$ and total buoyancy $b$. Away from the sponge layers at the ends of the channel, the governing equations are
\begin{equation}
 \begin{aligned}
 \partial_t b+u\,\partial_x b+w\,\partial_z b
   &=\kappa\nabla^2 b,\\
 \partial_t\omega+u\,\partial_x\omega+w\,\partial_z\omega
   &=\partial_x b+\nu\nabla^2\omega,\\
 -\nabla^2\psi&=\omega,\qquad (u,w)=(\partial_z\psi,-\partial_x\psi).
 \end{aligned}
\end{equation}
Here $\nu=0.01\,\mathrm{m^2\,s^{-1}}$ is the kinematic viscosity and $\kappa=0.003\,\mathrm{m^2\,s^{-1}}$ is the buoyancy diffusivity. As the wave tilts the buoyancy surfaces, the resulting horizontal gradient $\partial_x b$ drives the vorticity. At each stage of the time step, OLR solves the Poisson equation for the streamfunction using the current vorticity and recovers the velocity that transports buoyancy and vorticity. We track the leading wave and its wake through the displacement of the zero-buoyancy interface $b=0$.

Both ends of the channel are open. The horizontal coordinate runs from $x=0$ to $1800\,\mathrm{m}$ and the vertical coordinate $z$ increases upward from the bed, $z=-H(x)$, to a rigid lid at $z=0$. With lengths expressed in metres, the depth and background buoyancy are
\begin{equation}
 H(x)=72.5-27.5\tanh\!\left(\frac{x-850}{90}\right),\qquad
 b_0(z)=0.005\tanh\!\left(\frac{z+25}{6}\right),
\end{equation}
where buoyancy is in $\mathrm{m\,s^{-2}}$. The bed rises from a depth of $100\,\mathrm{m}$ offshore to $45\,\mathrm{m}$ on the shelf. In undisturbed water the zero-buoyancy surface lies at $z=-25\,\mathrm{m}$. Quintic tensor-product splines prescribe the initial streamfunction and buoyancy perturbation. The initial wave displaces the interface downward by approximately $16\,\mathrm{m}$ near $x=400\,\mathrm{m}$ and travels to the right.

Following the use of spectral discretizations for high-resolution internal-wave modelling~\cite{dunphy2011spectral}, OLR uses a terrain-following tensor-product Galerkin discretization with $385\times65$ nodes in reference coordinates. The velocity is the curl of the streamfunction. Divergence-free velocity tests eliminate pressure from the weak momentum equation, and a Galerkin transport equation advances buoyancy. The streamfunction space enforces impermeability and no slip at the bed and rigid lid, with zero normal diffusive buoyancy flux. Each open end has an independent streamfunction trace satisfying $\partial_t\psi+c_r\partial_{n_x}\psi=0$, with $c_r=0.4\,\mathrm{m\,s^{-1}}$ and the outward derivative taken at fixed physical elevation. The time derivative of the trace lifting enters the weak momentum equation, and the current normal velocity determines the advective flux at each opening. A $180\,\mathrm{m}$ sponge at each end relaxes horizontal velocity and buoyancy perturbations to zero, with a relaxation time of $50\,\mathrm{s}$ at the boundary.

MITgcm~\cite{marshall1997finite,adcroft2004overview} is a widely used general circulation model, and we therefore choose it for comparison. Here it uses its nonhydrostatic solver, second-order centred buoyancy advection and partial bottom cells on fixed depth levels. The models share the initial fields, prescribed bathymetry and sponge parameters. Both use the stabilized Adams--Bashforth II formula for explicit time stepping with $\Delta t=0.25\,\mathrm{s}$ and a stabilization parameter of $0.1$.

\begin{figure}[!htb]
\centering
\includegraphics[width=.96\linewidth]{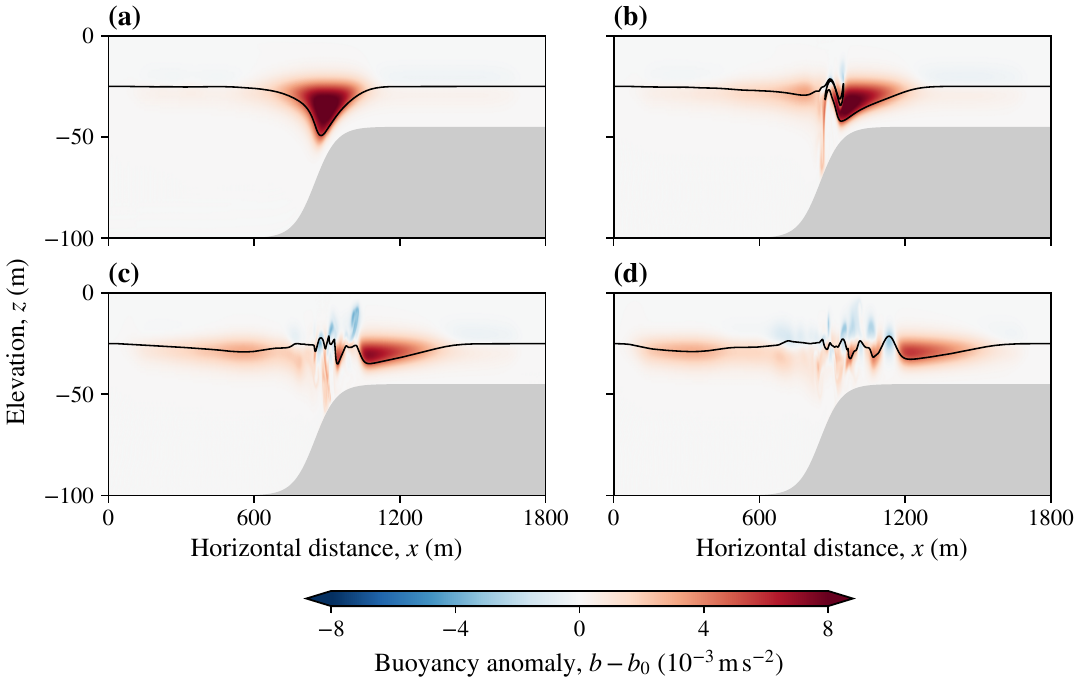}
\caption{Buoyancy anomaly $b-b_0$ computed by OLR with $385\times65$ terrain-following nodes. Panels (a)--(d) show $1200$, $1800$, $2400$ and $3000\,\mathrm{s}$ on a common colour scale. The black curve is the zero contour of total buoyancy. The grey region denotes the seabed.}
\label{fig:shelf-field}
\end{figure}

\begin{figure}[!htb]
\centering
\includegraphics[width=.96\linewidth]{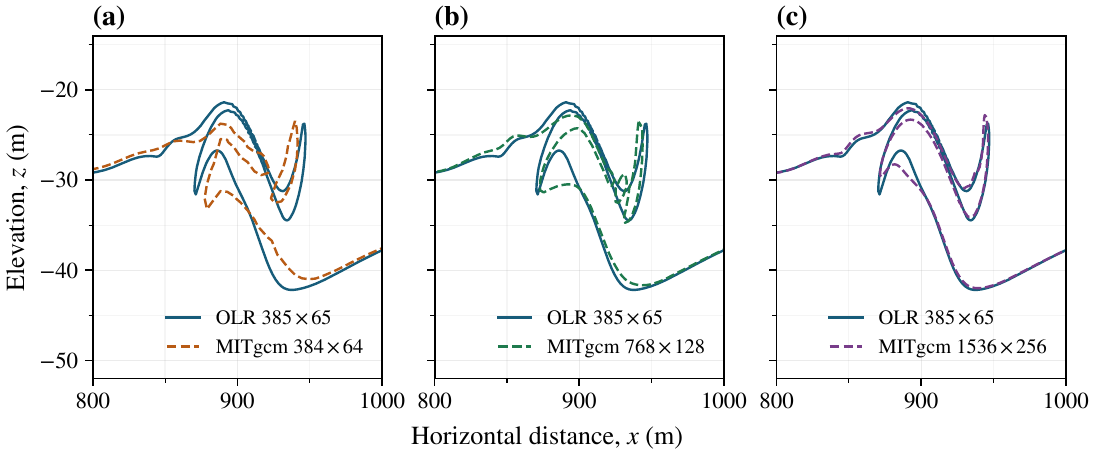}
\caption{Zero-buoyancy interface at $1800\,\mathrm{s}$. Each panel overlays the same $385\times65$ OLR contour (solid blue) with the MITgcm contour (dashed) at (a) $384\times64$, (b) $768\times128$, or (c) $1536\times256$. All panels show $800\le x\le1000\,\mathrm{m}$. The contours retain the multiple branches of the overturned interface.}
\label{fig:shelf-profiles}
\end{figure}

Figure~\ref{fig:shelf-field} shows the leading wave climbing the slope, overturning and leaving a wake. Figure~\ref{fig:shelf-profiles} magnifies the overturning interface at $1800\,\mathrm{s}$ and compares it with three MITgcm resolutions.

The coarsest MITgcm grid captures the leading trough and the overturning branches. With refinement, the trough and the main branches approach the fixed-resolution OLR contour, with local differences in shape. At a nominal resolution comparable to the coarsest MITgcm grid, OLR resolves the overturning structure seen on the finer grids.
\FloatBarrier

%% file: sections/acoustics.tex
\subsection{Acoustic pressure in a curved basin}
\label{sec:basin-acoustics}

The first problem is time-harmonic sound in a two-dimensional basin 4~km long, whose depth increases from 600~m at the end walls to 900~m in the middle. The complex pressure amplitude $p$ satisfies
\begin{equation}
 -\Delta p-k^2p=F,
\end{equation}
with zero pressure at the surface and zero normal derivative at the bed and the end walls, where $F$ is the source and the wavenumber $k$ corresponds to a frequency of 3~Hz in water with a small attenuation. Section~S3 of the supplementary material gives the geometry, the parameters and the closed form of $F$.

\begin{figure}[!htb]
\centering
\includegraphics[width=\linewidth]{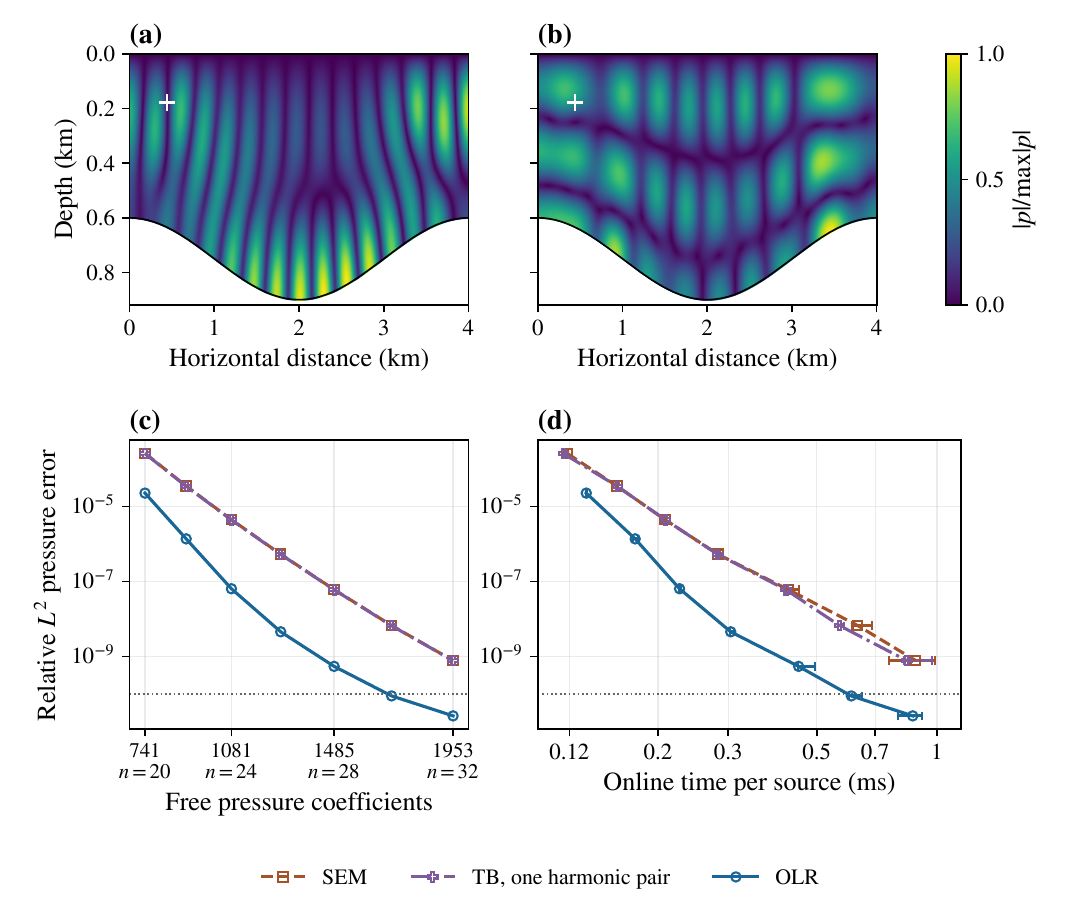}
\caption{Pressure in the curved basin. Reference pressure magnitude for the source centred at the white cross with (a) horizontal phase variation and (b) vertical phase variation, each scaled by its own maximum. (c) Geometric mean of the relative complex $L^2$ pressure error over the 16 sources, versus the number of free pressure coefficients, for $n=20,22,\ldots,32$. (d) The same errors versus online time per source, from source samples to pressure coefficients. Markers lie at the median of three timing series and horizontal bars span their range. The single-pair TB construction keeps one harmonic pair and uses polynomials for the remaining dimension. The dotted line marks $10^{-10}$.}
\label{fig:basin-acoustics}
\end{figure}

The source is a Gaussian patch with a standard deviation of 375~m. Every point of the patch oscillates at the same frequency, but the phase advances linearly in a prescribed direction, so that neighbouring points reach their maximum at different times. Changing this direction while keeping the centre, width and amplitude fixed changes the pattern of pressure throughout the basin (Fig.~\ref{fig:basin-acoustics}(a,b)), and with it the variations that the trial space has to resolve. We place the source at four centres away from the end walls, at two horizontal positions and two depths, and use four phase directions between horizontal and vertical, giving 16 sources in total.

The basin is covered by two bed-fitted elements, and the dimension $n$ in each reference direction increases from 20 to 32, giving between 741 and 1953 free pressure coefficients. SEM uses polynomials of degree $n-1$. OLR enriches degree-seven polynomials with all $(n-8)/2$ harmonic pairs of period $3/2$. The single-pair TB construction keeps only the first of these pairs and fills the remaining dimension with polynomials, as in Section~\ref{sec:square-recovery}. All three methods receive the same $48\times48$ source samples per element. Each factorizes its Helmholtz matrix once and reuses the factorization for every source, so that the online cost of a source consists of assembling the load and solving with the stored factors. The reference is an independent SEM solution of degree 47 on a finer mesh of eight elements, which agrees with a second reference on a mesh of 32 elements to about $2\times10^{-12}$.

At every order OLR is more accurate than SEM, by a factor of about 12 at $n=20$ and by more than 100 at $n=26$ and $n=28$ (Fig.~\ref{fig:basin-acoustics}(c)). Its error falls below $10^{-10}$ at $n=30$, whereas SEM still has an error of about $8\times10^{-10}$ at $n=32$. The single-pair TB construction is stable at every order, but its error differs from that of SEM by less than 2\%. As on the square and on the five-hole mesh, restricting the enrichment removes the instability of the general construction only by giving up the gain over polynomials.

The three methods solve systems of the same size with the same C++ static-condensation procedure, and their online times at equal $n$ agree to within about 14\%, rising from 0.12--0.13~ms per source at $n=20$ to 0.84--0.88~ms at $n=32$ (Fig.~\ref{fig:basin-acoustics}(d)). The gain in accuracy therefore carries over to cost. To reach $10^{-9}$, OLR needs 0.45~ms per source at $n=28$, while SEM and the single-pair construction need 0.84--0.88~ms at $n=32$.

The source centres are kept away from the end walls for a reason. Where the surface meets an end wall, a source that does not vanish there produces a weak corner singularity, and the solution can then be approximated only at an algebraic rate. For sources centred near the walls this limits all three methods to errors of about $10^{-8}$ on the two-element mesh, as Section~S3 shows. A mesh refined towards the corners would remove this limit but is not needed for the comparison made here.

%% file: sections/landau.tex
\subsection{Landau damping}
\label{sec:landau}

In a collisionless plasma, electrons with different velocities drift out of phase. The charge density and electric field of a plasma wave can then decay even as the electron distribution develops finer structure in velocity. This makes Landau damping a useful test of how spatial errors propagate through a coupled calculation. The field is obtained from a Poisson solve and acts back on the particles. We assess the effect of spatial discretization on this coupled evolution using errors in both the electric field and the electron distribution.

We solve the Vlasov--Poisson equations in two position and two velocity coordinates. In normalized plasma units (plasma frequency $\omega_p=1$), with stationary ions of unit density, the electron distribution $f(\mathbf x,\mathbf v,t)$, density $n_e$, electrostatic potential $\phi$, and electric field $\mathbf E$ satisfy
\begin{equation}
 \begin{aligned}
 \partial_t f+\mathbf v\cdot\nabla_{\mathbf x}f-\mathbf E\cdot\nabla_{\mathbf v}f&=0,
 & n_e&=\int_V f\,\mathrm d\mathbf v,\\
 -\nabla_{\mathbf x}^{2}\phi&=1-n_e,
 & \mathbf E&=-\nabla_{\mathbf x}\phi .
 \end{aligned}
\end{equation}
Electrons reflect specularly at the walls of the square $\Omega=[0,L]^2$, where $\partial_n\phi=0$. We truncate velocity space to $V=[-8,8]^2$ with zero normal flux. The initial condition is a small standing density wave,
\begin{equation}
 f(\mathbf x,\mathbf v,0)=F_0(\mathbf v)
 \big[1+10^{-3}\cos(3\pi x/L)\cos(3\pi y/L)\big],
 \qquad L=6\pi\sqrt{2},
\end{equation}
where $F_0$ is a Maxwellian proportional to $\exp(-|\mathbf v|^2/2)$ and normalized to unit density. The wave has three half-wavelengths along each axis and wavevector magnitude $|\mathbf k|=1/2$.

We vary the basis on a single spatial element, using $N=10,\allowbreak 12,\allowbreak 14,\allowbreak 18,\allowbreak 22,\allowbreak 24,\allowbreak 26$ nodes per axis. SEM uses polynomials of degree $N-1$, and OLR enriches degree-seven polynomials with $(N-8)/2$ harmonic pairs of period $T=1.5$. As in the curved basin, TB is represented by its stable single-pair form: polynomials of degree $N-3$ and one harmonic pair. Here we give TB the most favourable frequency, that of the initial standing mode, so that the initial perturbation lies in its space exactly. The same spatial basis represents the particle distribution and the potential and supplies their spatial derivatives. With the mean potential fixed, each method has $N^2-1$ independent potential coefficients. These calculations compare spatial bases in a coupled evolution. All three methods use the same OLR velocity derivatives on a $64\times64$ grid and the same time step $\Delta t=0.1$. Following the transport splitting of Cheng and Knorr~\cite{cheng1976integration}, we advance spatial streaming for half a step on either side of a full electric acceleration step. We use matrix exponentials for streaming and the explicit midpoint rule for acceleration.

For specular streaming, the two states at opposite normal velocities share endpoint degrees of freedom on a doubled interval. Exponentiating the assembled mass-inverted advection matrix advances this joined state. In velocity we use equispaced nodes, degree-five spline reconstruction with endpoint correction, eight-point element quadrature and the mass-inverted weak derivative with zero numerical flux at the cutoffs. The charge entering Poisson is the velocity integral on the spatial state nodes.

Writing $s(x)=\sin(3\pi x/L)$ and $c(x)=\cos(3\pi x/L)$, the longitudinal observable is
\begin{equation}
 E_{33}(t)=\frac{4}{\sqrt{2}L^2}\int_\Omega
 [E_x s(x)c(y)+E_y c(x)s(y)]\,\mathrm{d}x\,\mathrm{d}y .
\end{equation}

\begin{figure}[!htb]
\centering
\includegraphics[width=.95\linewidth]{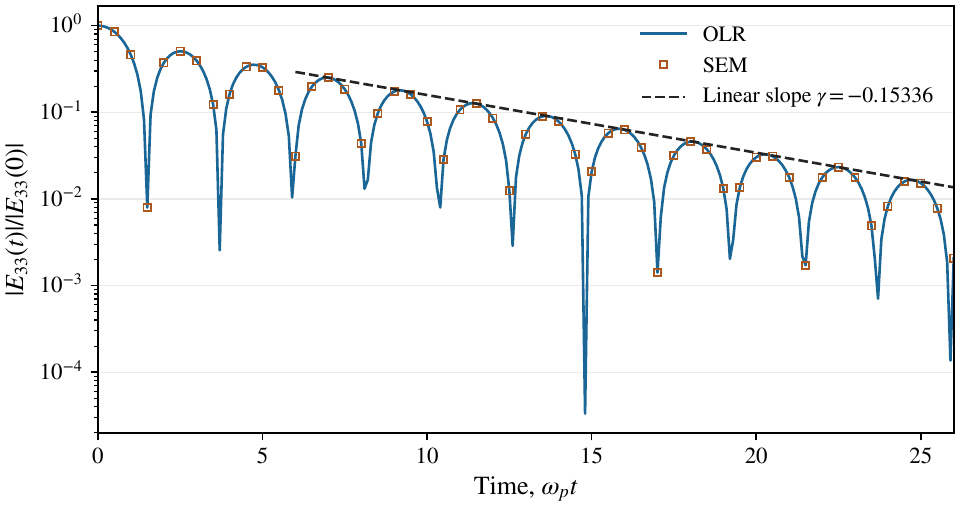}
\caption{Landau damping in the reflecting square at $|\mathbf k|=0.5$. The normalized magnitude of the longitudinal electric-field mode with three half-waves per axis is shown for OLR (line) and SEM (symbols every fifth time step), each with 143 potential degrees of freedom. The dashed line has the theoretical exponential decay rate, with its vertical position set by the OLR peaks over $6\leq t\leq26$.}
\label{fig:landau-damping}
\end{figure}

Figure~\ref{fig:landau-damping} follows the electric field projected onto the initial standing mode. At $N=12$ the SEM and OLR traces overlap on this scale. Fitting the peaks of the absolute amplitude over $6\leq t\leq26$ gives a damping rate of $-0.153213$ for both methods, within $0.10\%$ of $\gamma=-0.153359$, the linear-theory rate for a Maxwellian equilibrium at the same wavenumber~\cite{cheng2013recurrence}. This value serves as a reference for the linear rate and not as a solution of the reflecting square itself.

The rate alone therefore gives little indication of the accuracy of the evolved state. We compare each solution with a spatially refined SEM solution ($N=42$) at the same velocity resolution and time step. Writing $g=f-F_0$ and denoting the reference by a subscript $r$, we measure
\begin{equation}
 \epsilon_g(t)=\frac{\|g(t)-g_r(t)\|_{L^2(\Omega\times V)}}{\|g_r(t)\|_{L^2(\Omega\times V)}},
 \qquad
 \epsilon_E=\left(
 \frac{\int_6^{26}\|\mathbf E-\mathbf E_r\|_{L^2(\Omega)}^2\,\mathrm dt}
      {\int_6^{26}\|\mathbf E_r\|_{L^2(\Omega)}^2\,\mathrm dt}\right)^{1/2}.
\end{equation}
The first measure gives the error relative to the perturbation over the full phase space. The second weights the field error over the oscillations, including times when the standing field crosses zero. We use the same time window for the density perturbation $n_e-1$.

\begin{figure}[!htb]
\centering
\includegraphics[width=\linewidth]{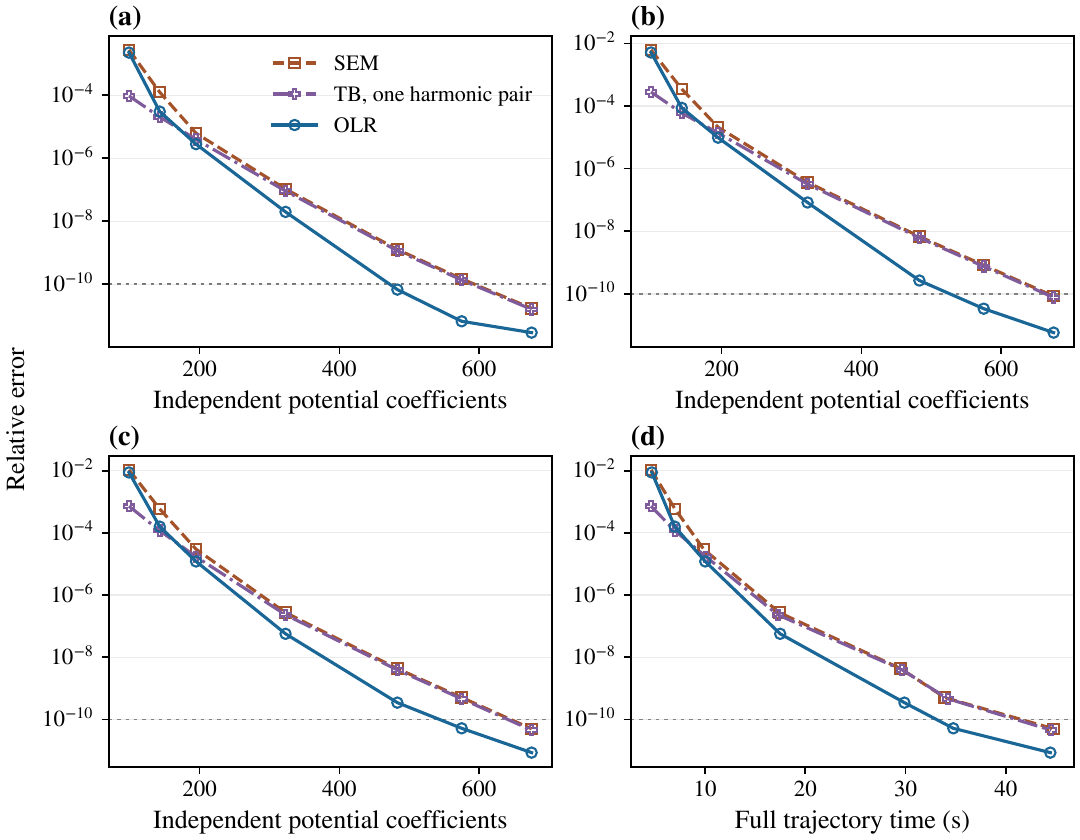}
\caption{Landau damping with SEM, single-pair TB and OLR in the reflecting square. Relative space--time errors over $6\leq t\leq26$ against the $N=42$ SEM reference for (a) the electric field and (b) the density perturbation. Terminal distribution error at $t=26$ versus (c) independent potential coefficients and (d) full trajectory wall time. The TB frequency matches the initial standing mode. The horizontal dotted line marks $10^{-10}$. Each time is the median of two passes in opposite orders, in which the three methods are timed alternately.}
\label{fig:landau-errors}
\end{figure}

At the two coarsest resolutions the single-pair TB construction is the most accurate of the three, because its harmonic pair represents the initial mode exactly (Fig.~\ref{fig:landau-errors}). From $N=14$ on, OLR is the most accurate, and its advantage grows with $N$. The single-pair construction then follows SEM closely, with errors between 9\% and 15\% below those of SEM from $N=18$ on. OLR first brings all three spatial errors below $10^{-10}$ with 575 potential coefficients, whereas SEM and the single-pair construction both need 675. The median full trajectory times at these resolutions are 34.8~s for OLR, 44.8~s for SEM and 44.5~s for TB, so OLR saves about a fifth of the time. Refining the SEM reference from $N=38$ to $N=42$ changes the three observables by at most $3.26\times10^{-12}$ in the corresponding relative norms.

\begin{figure}[!htb]
\centering
\includegraphics[width=\linewidth]{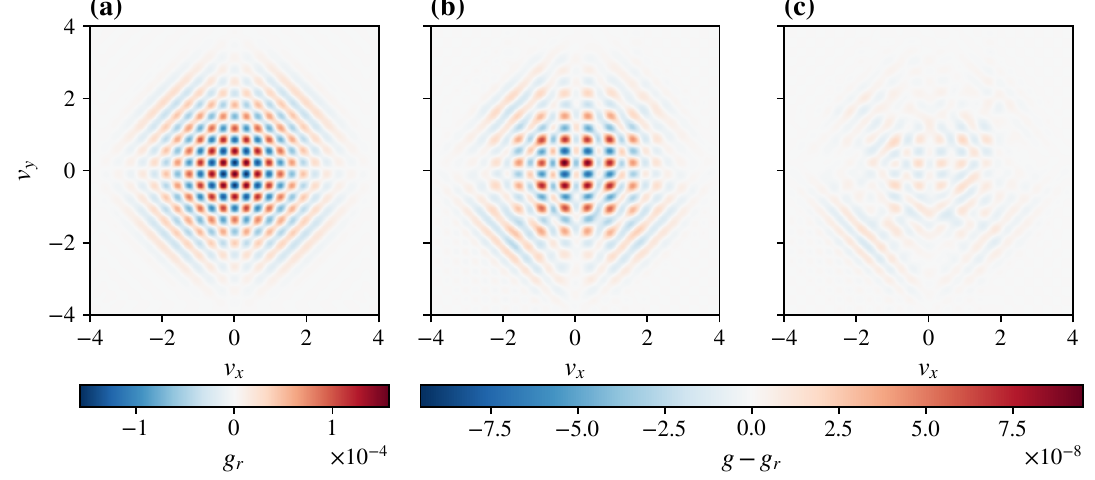}
\caption{Velocity-space slice at $(L/3,L/4)$ and $t=26$. (a) Distribution perturbation $g_r=f_r-F_0$ from an $N=24$ SEM solution, which agrees with the $N=42$ reference to about $5\times10^{-10}$. Signed differences $g-g_r$ for (b) SEM and (c) OLR ($T=1.5$), each with 143 potential degrees of freedom. Both error panels use the same zero-centred colour scale. All panels show the central region $[-4,4]^2$ of the velocity domain $[-8,8]^2$.}
\label{fig:landau-velocity-slice}
\end{figure}

Figure~\ref{fig:landau-velocity-slice} shows the velocity distribution at one interior point, $(x,y)=(L/3,L/4)$, at $t=26$. The reference perturbation changes sign repeatedly across the thermal core. The SEM error follows these oscillations, with its largest excursions near the centre of the velocity plane. The corresponding bands are weaker in OLR on the same colour scale. At this point the relative $L^2(V)$ error, integrated over the full velocity domain, is $4.70\times10^{-4}$ for SEM and $1.35\times10^{-4}$ for OLR. The slice shows the two bases whose spaces are chosen without reference to the initial condition. At this resolution the single-pair TB construction, whose frequency is tuned to the initial mode, is slightly more accurate still: its terminal distribution error is $1.17\times10^{-4}$, against $1.58\times10^{-4}$ for OLR and $5.88\times10^{-4}$ for SEM. From $N=14$ on, OLR is the most accurate of the three.

The endpoint distribution error ratios (SEM over OLR) are 1.22, 3.71 and 2.47 at 99, 143 and 195 potential unknowns. Swapping only the potential basis at 143 unknowns gives $\epsilon_g(26)=5.92\times10^{-4}$ with SEM transport and OLR potential. Swapping only the transport basis gives $1.74\times10^{-4}$ with OLR transport and SEM potential. The distribution gain is thus largely attributable to transport and the representation of the initial mode. At 143 potential coefficients, median full trajectory times are 6.99, 6.98 and 6.96~s for SEM, TB and OLR, respectively.

These gains concern the spatial discretization alone. When we compare the same 143-degree-of-freedom runs with a second SEM reference using 16 spatial nodes per axis, $80\times80$ velocity nodes and $\Delta t=0.05$, the electric-field differences are $0.2972\%$ for SEM and $0.2970\%$ for OLR. At this resolution the shared velocity and time discretizations thus dominate the field comparison, even though the distribution and field both distinguish the two spatial bases when those discretizations are held fixed.

%% file: sections/conclusions.tex
\section{Conclusions and discussion}
\label{sec:conclusions}

We have identified and resolved a fundamental finite-precision barrier in harmonically enriched polynomial Galerkin spaces, the local trial spaces of Tchebycheffian B-splines. Although enriching a polynomial basis with successive harmonic pairs improves the representation of oscillatory fields in exact arithmetic, standard double-precision basis conversions break down once multiple harmonic pairs are added because the enriched directions lie nearly inside the polynomial subspace. The nodal lifting theorem established in this work characterizes this mechanism: whenever the fundamental period exceeds the reference interval, nodal values determine the enriched field uniquely and depart from the polynomial interpolant solely through a rank-$2m$ correction spanning the directions that finite-precision arithmetic must preserve. Guided by this result, the orthogonalized Legendre remainder (OLR) construction computes the Legendre remainders of the harmonics outside the retained polynomial subspace analytically and orthogonalizes them before forming the nodal basis. In exact arithmetic it yields the identical trial space and Galerkin solution, while eliminating the cancellation bottleneck that previously prevented multi-harmonic enrichment from working reliably at high order in double precision.

The numerical experiments support this conclusion in two ways. On the annular sector, with the space, nodes, quadrature and solver held fixed, the deviation of the standard construction from a high-precision reference grows with the number of harmonic pairs and reaches the order of $10^{-6}$ with eight pairs, whereas OLR stays near machine precision. The ablation further shows that analytic remainders keep the tables faithful to the intended space and that orthogonalization keeps the nodal property of the basis intact to working precision. On the five-hole domain this deviation sets the attainable accuracy of the standard construction: its error bottoms out near $3\times10^{-10}$ and then degrades back toward $10^{-6}$ as further harmonic pairs are added, while OLR continues to converge past $10^{-12}$. Neither way of stabilizing the general construction changes this picture. Normalizing the endpoint equations does not prevent the breakdown, and keeping a single harmonic pair is stable but hardly more accurate than polynomial spectral elements. What limits the standard construction is the computation, not the space.

Once the accuracy of the enriched space is accessible, its smaller dimension at a prescribed accuracy translates into shorter solves. On the five-hole domain OLR reaches $10^{-10}$ in about a third less online time than polynomial spectral elements. In the curved acoustic basin, only OLR brings the pressure error below $10^{-10}$ within the tested range, and at $10^{-9}$ it needs about half the time per source of polynomial spectral elements and the single-pair construction. In Landau damping OLR brings the field, density and distribution errors below $10^{-10}$ with fewer potential coefficients and about a fifth less trajectory time. In internal-wave shoaling, serving as the streamfunction solver of a nonhydrostatic model, it resolves the overturning interface already at a coarse resolution.

Some points deserve discussion. First, the construction matters only when its error exceeds the other errors in the computation; when the target accuracy lies well above the error level of the standard construction, the two constructions give the same result. Second, a better trial space shortens the solve only when the data and the solver allow its accuracy to be reached. Coarsely sampled sources impose a common error floor on all spaces, and in coupled problems shared velocity and time discretizations can dominate the error of physical observables. Third, the construction addresses single-span harmonically enriched spaces; extending the same extraction and orthogonalization of remainders to multi-span spline spaces and exponential enrichment, and choosing nodes adapted to the enriched space, are natural next steps. By eliminating the finite-precision breakdown of multi-harmonic basis construction, OLR makes high-order harmonic enrichment a dependable Galerkin discretization across complex geometries and multiphysics problems.

%% file: sections/declarations.tex
\section*{CRediT authorship contribution statement}
\textbf{Mou Lin:} Conceptualization, Methodology, Software, Formal analysis, Investigation, Validation, Visualization, Data curation, Writing -- original draft, Writing -- review \& editing.
\textbf{Dongan Li:} Conceptualization, Methodology, Software, Formal analysis, Investigation, Validation, Visualization, Data curation, Writing -- original draft, Writing -- review \& editing.
\textbf{Xiaolin Bai:} Supervision, Investigation, Writing -- review \& editing.
\textbf{Shengli Chen:} Supervision, Resources, Project administration, Investigation, Funding acquisition, Writing -- review \& editing.

\section*{Declaration of generative AI and AI-assisted technologies in the manuscript preparation process}
During the preparation of this work the authors used ChatGPT and Codex (OpenAI) and Claude Opus 5.5 (Anthropic) to help draft and revise the manuscript and to implement code. After using these tools, the authors reviewed and edited the content as needed and take full responsibility for the content of the published article.

\section*{Declaration of competing interest}
The authors declare no known financial interests or personal relationships that could have influenced this work.

\section*{Data availability}
The source code, together with all benchmark datasets, ad-hoc comparison scripts and plotting scripts used to reproduce the figures and tables of this paper, is publicly available at \url{https://github.com/moulin1024/bspf}.

\section*{Acknowledgments}
{\sloppy This work was supported by the National Key R\&D Program of China [grant number 2024YFC3013200], the Shenzhen Science and Technology Innovation Committee [grant number KCXFZ20240903093900002] and the Guangdong Basic and Applied Basic Research Foundation [grant number 2022B1515130006]. The funding sources had no involvement in the study design, in the collection, analysis and interpretation of data, in the writing of the report, or in the decision to submit the article for publication.\par}

%% file: main.bbl
\begin{thebibliography}{10}
\expandafter\ifx\csname url\endcsname\relax
  \def\url#1{\texttt{#1}}\fi
\expandafter\ifx\csname urlprefix\endcsname\relax\def\urlprefix{URL }\fi
\expandafter\ifx\csname href\endcsname\relax
  \def\href#1#2{#2} \def\path#1{#1}\fi

\bibitem{melenk1996partition}
J.~M. Melenk, I.~Babu{\v{s}}ka, The partition of unity finite element method:
  Basic theory and applications, Comput. Methods Appl. Mech. Eng. 139 (1996)
  289--314.
\newblock \href {https://doi.org/10.1016/S0045-7825(96)01087-0}
  {\path{doi:10.1016/S0045-7825(96)01087-0}}.

\bibitem{strouboulis2001generalized}
T.~Strouboulis, K.~Copps, I.~Babu{\v{s}}ka, The generalized finite element
  method, Comput. Methods Appl. Mech. Eng. 190 (2001) 4081--4193.
\newblock \href {https://doi.org/10.1016/S0045-7825(01)00188-8}
  {\path{doi:10.1016/S0045-7825(01)00188-8}}.

\bibitem{hughes2005iga}
T.~J.~R. Hughes, J.~A. Cottrell, Y.~Bazilevs, Isogeometric analysis: {CAD},
  finite elements, {NURBS}, exact geometry and mesh refinement, Comput. Methods
  Appl. Mech. Eng. 194~(39--41) (2005) 4135--4195.
\newblock \href {https://doi.org/10.1016/j.cma.2004.10.008}
  {\path{doi:10.1016/j.cma.2004.10.008}}.

\bibitem{manni2011generalized}
C.~Manni, F.~Pelosi, M.~L. Sampoli, Generalized {B}-splines as a tool in
  isogeometric analysis, Comput. Methods Appl. Mech. Eng. 200 (2011) 867--881.
\newblock \href {https://doi.org/10.1016/j.cma.2010.10.010}
  {\path{doi:10.1016/j.cma.2010.10.010}}.

\bibitem{manni2011tension}
C.~Manni, F.~Pelosi, M.~L. Sampoli, Isogeometric analysis in
  advection--diffusion problems: Tension splines approximation, J. Comput.
  Appl. Math. 236 (2011) 511--528.
\newblock \href {https://doi.org/10.1016/j.cam.2011.05.029}
  {\path{doi:10.1016/j.cam.2011.05.029}}.

\bibitem{dinachandra2018puiga}
M.~Dinachandra, S.~Raju, Plane wave enriched partition of unity isogeometric
  analysis ({PUIGA}) for {2D-Helmholtz} problems, Comput. Methods Appl. Mech.
  Eng. 335 (2018) 380--402.
\newblock \href {https://doi.org/10.1016/j.cma.2018.02.020}
  {\path{doi:10.1016/j.cma.2018.02.020}}.

\bibitem{hiemstra2020tcheb}
R.~R. Hiemstra, T.~J.~R. Hughes, C.~Manni, H.~Speleers, D.~Toshniwal, A
  {Tchebycheffian} extension of multidegree {B}-splines: Algorithmic
  computation and properties, SIAM J. Numer. Anal. 58 (2020) 1138--1163.
\newblock \href {https://doi.org/10.1137/19M1263583}
  {\path{doi:10.1137/19M1263583}}.

\bibitem{raval2023tb}
K.~Raval, C.~Manni, H.~Speleers, {Tchebycheffian B}-splines in isogeometric
  {Galerkin} methods, Comput. Methods Appl. Mech. Eng. 403 (2023) 115648.
\newblock \href {https://doi.org/10.1016/j.cma.2022.115648}
  {\path{doi:10.1016/j.cma.2022.115648}}.

\bibitem{speleers1020}
H.~Speleers, Algorithm 1020: Computation of multi-degree {Tchebycheffian
  B}-splines, ACM Trans. Math. Softw. 48~(1) (2022) 12:1--12:31.
\newblock \href {https://doi.org/10.1145/3478686} {\path{doi:10.1145/3478686}}.

\bibitem{huybrechs2010fourier}
D.~Huybrechs, On the {Fourier} extension of nonperiodic functions, SIAM J.
  Numer. Anal. 47~(6) (2010) 4326--4355.
\newblock \href {https://doi.org/10.1137/090752456}
  {\path{doi:10.1137/090752456}}.

\bibitem{adcock2014resolution}
B.~Adcock, D.~Huybrechs, On the resolution power of {Fourier} extensions for
  oscillatory functions, J. Comput. Appl. Math. 260 (2014) 312--336.
\newblock \href {https://doi.org/10.1016/j.cam.2013.09.069}
  {\path{doi:10.1016/j.cam.2013.09.069}}.

\bibitem{adcock2014stability}
B.~Adcock, D.~Huybrechs, J.~Mart{\'i}n-Vaquero, On the numerical stability of
  {Fourier} extensions, Found. Comput. Math. 14~(4) (2014) 635--687.
\newblock \href {https://doi.org/10.1007/s10208-013-9158-8}
  {\path{doi:10.1007/s10208-013-9158-8}}.

\bibitem{babuska2012stable}
I.~Babu{\v{s}}ka, U.~Banerjee, Stable generalized finite element method
  ({SGFEM}), Comput. Methods Appl. Mech. Eng. 201--204 (2012) 91--111.
\newblock \href {https://doi.org/10.1016/j.cma.2011.09.012}
  {\path{doi:10.1016/j.cma.2011.09.012}}.

\bibitem{agathos2019unified}
K.~Agathos, E.~Chatzi, S.~P.~A. Bordas, A unified enrichment approach
  addressing blending and conditioning issues in enriched finite elements,
  Comput. Methods Appl. Mech. Eng. 349 (2019) 673--700.
\newblock \href {https://doi.org/10.1016/j.cma.2019.02.005}
  {\path{doi:10.1016/j.cma.2019.02.005}}.

\bibitem{rufus2021orthogonalized}
N.~D. Rufus, B.~Kanungo, V.~Gavini, Fast and robust all-electron density
  functional theory calculations in solids using orthogonalized enriched finite
  elements, Phys. Rev. B 104 (2021) 085112.
\newblock \href {https://doi.org/10.1103/PhysRevB.104.085112}
  {\path{doi:10.1103/PhysRevB.104.085112}}.

\bibitem{olto2022stabilized}
S.~Olto, H.~B{\'e}riot, S.~{Le Bras}, H.~Denayer, A high-order stabilized
  finite-element model for the linearized {Navier--Stokes} equations, in:
  Proceedings of INTER-NOISE 2022, 2022, pp. 2259--2270.
\newblock \href {https://doi.org/10.3397/IN_2022_0324}
  {\path{doi:10.3397/IN_2022_0324}}.

\bibitem{fornberg2011stable}
B.~Fornberg, E.~Larsson, N.~Flyer, Stable computations with {Gaussian} radial
  basis functions, SIAM J. Sci. Comput. 33~(2) (2011) 869--892.
\newblock \href {https://doi.org/10.1137/09076756X}
  {\path{doi:10.1137/09076756X}}.

\bibitem{li2027bspf}
D.~Li, M.~Lin, S.~Cao, S.~Chen, A flexible {B}-spline-{Fourier} pseudospectral
  method with applications to nonlinear waves, J. Comput. Phys. 570 (2027)
  115560.
\newblock \href {https://doi.org/10.1016/j.jcp.2026.115560}
  {\path{doi:10.1016/j.jcp.2026.115560}}.

\bibitem{carnicer2004critical}
J.~M. Carnicer, E.~Mainar, J.~M. Pe{\~n}a, Critical length for design purposes
  and extended {Chebyshev} spaces, Constr. Approx. 20 (2004) 55--71.
\newblock \href {https://doi.org/10.1007/s00365-002-0530-1}
  {\path{doi:10.1007/s00365-002-0530-1}}.

\bibitem{beccari2020critical}
C.~V. Beccari, G.~Casciola, M.-L. Mazure, Critical length: An alternative
  approach, J. Comput. Appl. Math. 370 (2020) 112603.
\newblock \href {https://doi.org/10.1016/j.cam.2019.112603}
  {\path{doi:10.1016/j.cam.2019.112603}}.

\bibitem{berrut2004barycentric}
J.-P. Berrut, L.~N. Trefethen, Barycentric {Lagrange} interpolation, SIAM Rev.
  46 (2004) 501--517.
\newblock \href {https://doi.org/10.1137/S0036144502417715}
  {\path{doi:10.1137/S0036144502417715}}.

\bibitem{lynch1964direct}
R.~E. Lynch, J.~R. Rice, D.~H. Thomas, Direct solution of partial difference
  equations by tensor product methods, Numer. Math. 6 (1964) 185--199.
\newblock \href {https://doi.org/10.1007/BF01386067}
  {\path{doi:10.1007/BF01386067}}.

\bibitem{bruno2026fccorners}
O.~P. Bruno, A.~Yang, Two dimensional {Fourier} continuation for domains with
  corners, Preprint, arXiv:2604.22111 (2026).
\newblock \href {http://arxiv.org/abs/2604.22111} {\path{arXiv:2604.22111}},
  \href {https://doi.org/10.48550/arXiv.2604.22111}
  {\path{doi:10.48550/arXiv.2604.22111}}.

\bibitem{cheng1976integration}
C.~Z. Cheng, G.~Knorr, The integration of the {Vlasov} equation in
  configuration space, J. Comput. Phys. 22~(3) (1976) 330--351.
\newblock \href {https://doi.org/10.1016/0021-9991(76)90053-X}
  {\path{doi:10.1016/0021-9991(76)90053-X}}.

\bibitem{cheng2013recurrence}
Y.~Cheng, I.~M. Gamba, P.~J. Morrison, Study of conservation and recurrence of
  {Runge--Kutta} discontinuous {Galerkin} schemes for {Vlasov--Poisson}
  systems, J. Sci. Comput. 56 (2013) 319--349.
\newblock \href {https://doi.org/10.1007/s10915-012-9680-x}
  {\path{doi:10.1007/s10915-012-9680-x}}.

\bibitem{dunphy2011spectral}
M.~Dunphy, C.~Subich, M.~Stastna, Spectral methods for internal waves:
  indistinguishable density profiles and double-humped solitary waves,
  Nonlinear Process. Geophys. 18~(3) (2011) 351--358.
\newblock \href {https://doi.org/10.5194/npg-18-351-2011}
  {\path{doi:10.5194/npg-18-351-2011}}.

\bibitem{marshall1997finite}
J.~Marshall, A.~Adcroft, C.~Hill, L.~Perelman, C.~Heisey, A finite-volume,
  incompressible {Navier Stokes} model for studies of the ocean on parallel
  computers, J. Geophys. Res. Oceans 102~(C3) (1997) 5753--5766.
\newblock \href {https://doi.org/10.1029/96JC02775}
  {\path{doi:10.1029/96JC02775}}.

\bibitem{adcroft2004overview}
A.~Adcroft, C.~Hill, J.-M. Campin, J.~Marshall, P.~Heimbach,
  \href{https://www.ecmwf.int/en/elibrary/73385-overview-formulation-and-numerics-mit-gcm}{Overview
  of the formulation and numerics of the {MIT GCM}}, in: Seminar on Recent
  Developments in Numerical Methods for Atmospheric and Ocean Modelling, ECMWF,
  2004, pp. 139--149, last accessed 7 December 2026.
\newline\urlprefix\url{https://www.ecmwf.int/en/elibrary/73385-overview-formulation-and-numerics-mit-gcm}

\end{thebibliography}
